\documentclass[pdflatex,sn-mathphys-num]{sn-jnl}

\usepackage{amsmath,amssymb,amsthm,mathtools,mathrsfs}
\usepackage{booktabs,array,float}

\providecommand{\burl}[1]{\url{#1}}
\usepackage{enumitem}
\usepackage{algorithm}
\usepackage{algpseudocode}
\algrenewcommand\algorithmicrequire{\textbf{Input:}}
\algrenewcommand\algorithmicensure{\textbf{Output:}}
\usepackage{graphicx,xcolor}
\usepackage{subcaption}

\counterwithin{algorithm}{section}
\usepackage{pgfplots}
\usepgfplotslibrary{groupplots}
\pgfplotsset{compat=1.18}
\pgfplotsset{grid style={dotted,gray}}

\theoremstyle{thmstyleone}
\newtheorem{theorem}{Theorem}[section]
\newtheorem{lemma}[theorem]{Lemma}

\newtheorem{corollary}[theorem]{Corollary}
\theoremstyle{thmstylethree}
\newtheorem{assumption}[theorem]{Assumption}

\theoremstyle{thmstyletwo}
\newtheorem{remark}[theorem]{Remark}

\newcommand{\R}{\mathbb R}
\newcommand{\N}{\mathbb N}
\newcommand{\D}{\mathrm d}
\newcommand{\U}{\mathcal U}

\newcommand{\F}{\mathcal F}
\DeclareMathOperator*{\argmin}{arg\,min}

\newcommand{\E}[1]{\mathbb{E}\left[#1\right]}
\newcommand{\Pp}[1]{\mathbb{P}\left[#1\right]}
\newcommand{\NNk}[3]{k^{#1}_{#2}(#3)}
\newcommand{\norm}[1]{\left\lVert#1\right\rVert}
\newcommand{\cOrd}[1]{\mathcal{O}\left(n^{#1}\right)}
\newcommand{\innerp}[1]{\left\langle#1\right\rangle}

\definecolor{PlotColor1}{RGB}{0,114,189}
\definecolor{PlotColor2}{RGB}{217,83,25}
\definecolor{PlotColor3}{rgb}{0.7,0.2,0.55}

\begin{document}

\title{A Stochastic Approximation Method with Gradient Reuse and Optimal Convergence Rates}

\author[1]{\fnm{Caroline} \sur{Geiersbach}}\email{caroline.geiersbach@aau.at}
\author[2]{\fnm{Lukas} \sur{Pflug}}\email{lukas.pflug@fau.de}
\author*[2]{\fnm{Andrian} \sur{Uihlein}}\email{andrian.uihlein@fau.de}

\affil[1]{\orgdiv{Department of Mathematics}, \orgname{University of Klagenfurt}, \orgaddress{\street{Universitätsstraße 65-67}, \city{Klagenfurt}, \postcode{9020}, \country{Austria}}}
\affil[2]{\orgdiv{Department of Mathematics}, \orgname{Friedrich-Alexander-Universität Erlangen-Nürnberg}, \orgaddress{\street{Cauerstraße 11}, \city{Erlangen}, \postcode{91058}, \country{Germany}}}


\abstract{
    We introduce a stochastic gradient method that attains a minimax-optimal rate in terms of stochastic gradient evaluations, using only a single new evaluation per iteration. CARGO (\emph{\textbf{C}orrected \textbf{A}ggregation of \textbf{R}eused \textbf{G}radient \textbf{O}bservations}) exploits regularity of stochastic gradients by reusing previously computed sample information through a nearest-neighbor surrogate model with a correction at one fresh sample, yielding a conditionally unbiased estimator. For strongly convex optimization problems in Hilbert spaces with jointly Lipschitz continuous stochastic gradients and a sampling measure satisfying a lower mass condition with exponent $d$, we establish the last-iterate root mean square error rate $n^{-1/2-1/d}$ for suitable harmonic step sizes. We also prove a matching minimax lower bound that remains valid for algorithms with adaptively chosen gradient queries. Further results establish convergence rates for constant and nonharmonic step sizes and almost sure strong convergence under suitable conditions. Numerical experiments, including noninteger effective stochastic dimensions and a PDE-constrained optimal control problem under uncertainty, support the predicted rates. 
}
\maketitle

\section{Introduction}
We consider stochastic optimization problems of the form
\begin{equation}\label{eq:minimization-problem}
    \min_{u\in\U} j(u),\quad j(u):=\E{J(u,\xi)},
\end{equation}
where $\U$ is assumed to be a nonempty, closed and convex subset of a real separable Hilbert space $(H,\innerp{\cdot,\cdot}_H)$, while the random variable $\xi$ is supported in the bounded set $\Xi\subset\R^{d_\Xi}$ with the law $\mu$. Specifically, we are interested in settings in which the stochastic gradient belongs to a Hilbert space. An early contribution to the convergence theory for stochastic approximation methods was given in \cite{Culioli1990}. Driven by applications in PDE-constrained optimization, subsequent research incorporated into the convergence analysis the numerical errors arising from the state and adjoint PDE solves required to construct the stochastic gradient~\cite{Geiersbach2019,Geiersbach2020,Martin2021,Martin2021a}. Other developments in this vein include applications to inverse problems \cite{Dippon2023}, accelerated variants \cite{Toraman2023}, and solving of stochastic variational inequalities \cite{Gong2025a}.

The classical stochastic gradient (SG) method replaces the exact gradient of $j$ by a single stochastic gradient evaluated at an independently drawn sample, reducing the numerical effort to only one new first-order oracle call per iteration~\cite{Robbins1951}. For strongly convex problems and suitable step size strategies, the resulting root-mean-square-error typically exhibits the classical Monte Carlo (MC) rate $n^{-1/2}$, independent of the stochastic dimension~\cite{Bottou2018}. 

Since the specific rate $n^{-1/2}$ is a remnant of the variance in MC, a large class of variance-reduction methods has been developed to improve upon this behavior. For finite-sum objectives, methods such as SAG~\cite{Schmidt2016}, SAGA~\cite{SAGA}, SVRG~\cite{SVRG}, and SARAH~\cite{SARAH} reuse gradient information from previous iterations or other reference points to construct estimators with decreasing variance, see also~\cite{Gower2020a,Gower2020b}. Related variance-reduction techniques have also been developed for general stochastic optimization problems, see, e.g.,~\cite{Frostig2015,Fang2018,Cutkosky2019}. These methods primarily exploit regularity of the stochastic gradient with respect to the design variable. For nonconvex problems, such techniques have been shown to achieve optimal convergence rates under suitable regularity assumptions, see~\cite{Arjevani2022}.

The multi-iteration stochastic estimator (MICE)~\cite{AndrCarlon2026} constructs a hierarchy of control variates along the optimization trajectory. Instead of estimating the expected gradient at the current iterate entirely from new samples, MICE expresses it through a sequence of corrections between previous iterates. As iterates become close, these differences typically have much smaller variance than the individual stochastic gradients. MICE adaptively selects which previous iterates to retain and how many samples to assign to the corresponding differences in order to obtain an accurate estimate of the current expected gradient at low sampling cost.

SG-LSCV takes a different approach and exploits regularity with respect to the random parameter~\cite{Nobile2025}. It uses stored gradients to fit a weighted least-squares surrogate and obtains a conditionally unbiased gradient estimator with one fresh sample per iteration for a fixed sampling measure. Its convergence analysis is expressed in terms of best approximation errors in prescribed spaces. Here, instead, we analyze a design-dependent nearest neighbor predictor and obtain a sharp rate from joint Lipschitz continuity and a lower mass condition.

The continuous stochastic gradient (CSG) method takes yet another sample-reuse approach~\cite{Pflug2020}. Like SG-LSCV, CSG stores stochastic gradients computed during previous iterations, but does not fit a global surrogate in a prescribed approximation space. Instead, when approximating the expected gradient at the current iterate, CSG assigns previously computed gradients to regions of the random parameter space through design-dependent nearest-neighbor weights. In this way, nearby previously sampled design-parameter pairs provide a piecewise constant approximation of the current stochastic gradient, which can then be integrated with respect to $\mu$. As more samples are accumulated, the nearest-neighbor approximation becomes increasingly accurate, resulting in almost sure convergence of the optimization iterates as well as gradient approximations~\cite{Grieshammer2023}.

Obtaining sharp convergence rates for CSG is more subtle. The nearest-neighbor approximation error is generally neither conditionally centered nor independent of the optimization trajectory, so standard arguments do not apply directly. At the same time, numerical experiments indicate that CSG can converge considerably faster than what is suggested by the magnitude of local nearest-neighbor errors alone. A possible explanation is that these local errors partially cancel (see Section~\ref{subec:CSGCancellation}). While this spatial cancellation provides useful intuition, it is \emph{not} an established property of CSG and does \emph{not} hold in general.

In this contribution, we establish a sharp last-iterate convergence rate for CARGO (\emph{\textbf{C}orrected \textbf{A}ggregation of \textbf{R}eused \textbf{G}radient \textbf{O}bservations}), a conditionally unbiased modification of CSG requiring one new stochastic gradient evaluation per iteration. The key analytical step is to control the predictor error caused by reusing gradients evaluated at earlier iterations (Lemma~\ref{lem:PastOnlyPredictor}). Under suitable regularity assumptions as well as harmonic step sizes, CARGO  produces a sequence of iterates $(u_n)_{n\in\N}$ with a root-mean-square error rate of
\[
\left(\E{\norm{u_n-u^\ast}_H^2}\right)^{1/2} \le Cn^{-1/2-1/d},\qquad u^\ast=\argmin_{u\in\U} j(u).
\]
Here, $d>0$ denotes the exponent in a lower mass condition on the probability measure, see Assumption~\ref{assum:GeometryAndRegularity}. We refer to $d$ as the effective stochastic dimension, which need not coincide with the ambient dimension $d_\Xi$.

For every $d>0$, we establish a matching minimax lower bound on a suitable problem class, even for adaptively chosen gradient queries. This also means that, in terms of first-order oracle calls, the stochastic optimization problem attains the same worst-case rate exponent as the corresponding integration problem~\cite{Bakhvalov1959,Novak2016}. Remark~\ref{rem:FamilyAlgorithms} discusses how the approximation and averaging mechanism can be combined with different allocations of gradient evaluations.

\section{Problem formulation and construction of CARGO }
We first introduce the notation used throughout this contribution and then derive the proposed method directly from the nearest-neighbor approximation underlying standard CSG. As it turns out, the final construction is closely related to leave-one-out nearest-neighbor control variates for numerical integration~\cite{Leluc2025}.
\subsection{Problem setting and notation}
Let $(H,\innerp{\cdot,\cdot}_H)$ be a real separable Hilbert space with induced norm $\norm{\cdot}_H$, let $\U\subseteq H$ denote the feasible set and let $\mu$ be a Borel probability measure on $\Xi\subset\R^{d_\Xi}$. Throughout, we equip $\R^{d_\Xi}$ with a norm $\norm{\cdot}_\Xi$ and denote by $\mathcal{B}(\xi,r)$ the ball with center $\xi$ and radius $r$ with respect to this norm. Then, problem~\eqref{eq:minimization-problem} reads
\[
\min_{u\in\U} j(u),\quad j(u):=\E{J(u,\xi)} = \int_\Xi J(u,\xi)\mu(\D\xi).
\]
Whenever $J(\cdot,\xi)$ is Fréchet differentiable, we denote by $G(u,\xi):=\nabla_1 J(u,\xi)\in H$ the Riesz representative of its derivative, i.e., $D_1 J(u,\xi)[v] = \innerp{G(u,\xi),v}_H$ for all $v\in H$.
Moreover, we write
\[
g(u):=\nabla j(u) = \int_\Xi G(u,\xi)\mu(\D\xi) \in H,
\]
where the integral is understood in the Bochner sense. Throughout, we assume that $J(u,\cdot)$ is integrable for every $u\in\U$ and that differentiation and integration can be interchanged.

Let $(\xi_i)_{i\in\N}$ be an i.i.d. sequence with law $\mu$. Let $\mathcal F_0$ be the trivial $\sigma$-algebra and let $\mathcal{F}_n := \sigma(\xi_1,\ldots,\xi_n)$, $n\geq 1$, denote the natural filtration generated by the sequence $(\xi_i)_{i\leq n}$.
Starting from a deterministic initial point $u_1\in\U$, it can be shown that the iterate $u_n$ is $\mathcal{F}_{n-1}$-measurable, see Lemma~\ref{lem:WeightsMeasurable}. We define the generalized nearest-neighbor index among the first $m$ samples by
\[
\NNk{m}{n}{\xi} := \max\,\argmin_{1\le i\le m} \left(\norm{u_n-u_i}_H^2+\norm{\xi-\xi_i}_\Xi^2\right).
\]
The corresponding nearest-neighbor cells and their weights are denoted by
\begin{equation}\label{eq:DefinitionWeights}
A_{i,n}^{(m)}:=\left\{\xi\in\Xi\,:\,\NNk{m}{n}{\xi}=i\right\},\quad \alpha_{i,n}^{(m)}:=\mu\left(A_{i,n}^{(m)}\right).
\end{equation}
Consequently, the nearest-neighbor approximation of the stochastic gradient integrates to
\[
\int_\Xi G\left(u_{\NNk{m}{n}{\xi}},\xi_{\NNk{m}{n}{\xi}}\right)\mu(\D\xi) = \sum_{i=1}^m \alpha_{i,n}^{(m)}G(u_i,\xi_i).
\]

\subsection{Standard CSG and cancellation of errors}\label{subec:CSGCancellation}
At iteration $n$, standard CSG uses all samples available up to and including the current sample, constructing the piecewise constant predictor
\[
H_n^\mathrm{CSG}(\xi):= G\left(u_{\NNk{n}{n}{\xi}},\xi_{\NNk{n}{n}{\xi}}\right)
\]
and approximating the exact gradient by
\[
\hat{g}_n^\mathrm{CSG} := \int_\Xi H_n^\mathrm{CSG}(\xi)\mu(\D\xi) = \sum_{i=1}^n \alpha_{i,n}^{(n)}G(u_i,\xi_i).
\]
Thus, each gradient sample contributes according to the measure of its associated nearest-neighbor cell. The CSG approximation error is given by
\[
\norm{\hat{g}_n^\mathrm{CSG}-g(u_n)}_H = \norm{\int_\Xi \left(H_n^\mathrm{CSG}(\xi)-G(u_n,\xi)\right)\mu(\D\xi)}_H.
\]
Local approximation errors may partially cancel upon integration, making bounds based on their magnitudes pessimistic. Such cancellation, however, is not guaranteed.

\subsection{The conditionally unbiased CARGO  estimator}
Rather than relying on spatial cancellations within individual gradient approximations, CARGO  enforces cancellation across optimization iterations. Given a suitable predictor $H_n$ of the stochastic gradient, we can write
\begin{equation}\label{eq:GradientApproximator}
g(u_n) = \underbrace{\int_\Xi H_n(\xi)\mu(\D\xi)}_{=:h_n} + \int_\Xi\big(G(u_n,\xi)-H_n(\xi)\big)\mu(\D\xi).
\end{equation}
Approximating the residual term by using only the current sample, we have
\[
\hat{g}_n := h_n + G(u_n,\xi_n)-H_n(\xi_n).
\]
Note that choosing $H_n=H_n^\mathrm{CSG}$ would simply recover the standard CSG estimator $\hat{g}_n^\mathrm{CSG}$. Instead, we construct the nearest-neighbor predictor exclusively from past samples, i.e.,
\begin{equation}\label{eq:DefinitionHn}
H_n(\xi):= G\left(u_{\NNk{n-1}{n}{\xi}},\xi_{\NNk{n-1}{n}{\xi}}\right),\quad n\ge 2,
\end{equation}
with $H_1=0$. The crucial property of this construction becomes apparent when considering the approximation error
\begin{equation*}
\label{eq:approximation-error}
e_n:=\hat{g}_n-g(u_n) = G(u_n,\xi_n)-H_n(\xi_n)-\int_\Xi\big(G(u_n,\xi)-H_n(\xi)\big)\mu(\D\xi).
\end{equation*}
Since $u_n$ and $H_n$ depend only on past information and $\xi_n$ is independent of $\mathcal{F}_{n-1}$, we have $\E{e_n\mid \mathcal{F}_{n-1}} = 0$. Thus, in CARGO, the nearest-neighbor predictor is intended to reduce approximation errors as more and more samples become available, while conditional unbiasedness of the estimators enables cancellation to occur across optimization iterations, see Lemma~\ref{lem:UnbiasedError}. The resulting CARGO  scheme is given in Algorithm~\ref{alg:Algo}.

\begin{algorithm}
    \begin{algorithmic}[1]
        \Require Initial iterate $u_1\in\U$, step size sequence $(\tau_n)_{n\in \N}$
        \For{$n=1,\ldots,N$}
            \State Construct $H_n$ according to~\eqref{eq:DefinitionHn}
            \State Set $h_n:=\displaystyle \sum_{i=1}^{n-1}\alpha_{i,n}^{(n-1)}G(u_i,\xi_i)$
            \State Draw $\xi_n\sim\mu$ and evaluate $G(u_n,\xi_n)$
            \State Set $\hat{g}_n=h_n+G(u_n,\xi_n)-H_n(\xi_n)$
            \State Update $u_{n+1}=\pi_\U(u_n-\tau_n\hat{g}_n)$
        \EndFor
    \end{algorithmic}
    \caption{CARGO }
        \label{alg:Algo}
\end{algorithm}
\subsection{Relation to leave-one-out integration}
The construction of the estimator is related to the control neighbors approach for Monte Carlo integration~\cite{Leluc2025}. Following the notation therein, an approximation to the integral $\mu(\varphi):=\int\varphi\D\mu$ is built from i.i.d. samples $X_1,\ldots,X_n$ by
\[
\hat{\mu}_n^{\mathrm{(NN-loo)}}(\varphi)=\frac{1}{n}\sum_{i=1}^n\left[\varphi(X_i)-\left\{\hat{\varphi}_n^{(i)}(X_i)-\mu\big(\hat{\varphi}_n^{(i)}\big)\right\}\right],
\]
where $\hat{\varphi}_n^{(i)}$ denotes the nearest-neighbor predictor constructed from all samples except $X_i$. This exclusion ensures that each summand is an unbiased estimator of $\mu(\varphi)$, resulting in a root-mean-square convergence rate of $n^{-1/2-1/d}$ for Lipschitz integrands under suitable assumptions~\cite[Theorem 1]{Leluc2025}.

In CARGO, however, the integrand $G(u_n,\cdot)$ changes with the iterate and stored gradients originate from earlier designs. Lemma~\ref{lem:PastOnlyPredictor} controls this history-dependent predictor error by a recent-iterate term and the spatial approximation term $n^{-2/d}$, allowing the optimization recursion to close.

\section{Convergence results}
To establish convergence rates for CARGO, we impose the following assumptions on geometry and regularity:
\begin{assumption}\label{assum:GeometryAndRegularity}
    $\U\subseteq H$ is a nonempty, closed and convex subset of a separable Hilbert space. $\Xi\subseteq\R^{d_\Xi}$ is compact. There exist $d,c_0,r_0>0$ such that the probability law $\mu$ satisfies
    \begin{equation}\label{eq:LowerMassCondition}
    \mu\big(\mathcal{B}(\xi,r)\cap\Xi\big)\ge c_0r^d,\quad \xi\in\Xi,\quad 0<r\le r_0.
    \end{equation}
    The stochastic gradient $G$ is $L_G$-jointly Lipschitz, i.e., there exists $L_G>0$ such that
    \[
    \norm{G(u_1,\xi_1)-G(u_2,\xi_2)}_H \le L_G \big( \norm{u_1-u_2}_H + \norm{\xi_1-\xi_2}_{\Xi} \big) \quad \forall u_1, u_2 \in \mathcal{U}, \forall \xi_1, \xi_2 \in \Xi
    \]
    and the objective is $\lambda$-strongly convex and $L$-smooth, i.e., there exist $\lambda>0$ and $L>0$ such that
    \[
    \begin{aligned}
    \left\langle g(u_1)-g(u_2),u_1-u_2\right\rangle_H &\ge \lambda\norm{u_1-u_2}_H^2,\\
    \norm{g(u_1)-g(u_2)}_H&\le L\norm{u_1-u_2}_H \quad \forall u_1, u_2 \in \mathcal{U}.
    \end{aligned}
    \]
\end{assumption}
Under these assumptions, there exists a unique minimizer $u^\ast\in\U$ of~\eqref{eq:minimization-problem}. Moreover, the projection $\pi_\U(u)=\argmin_{v \in \U} \|u-v\|_H$ onto the set $\U$ is well-defined for any $u\in H$.

\begin{remark}
We define the effective stochastic dimension as the infimum of all admissible exponents in~\eqref{eq:LowerMassCondition}. Throughout, we choose $d$ to be the effective stochastic dimension whenever this infimum is positive and attained. Otherwise, $d$ may be chosen arbitrarily close to the infimum. Specifically, $d$ need not coincide with the ambient dimension $d_\Xi$. 
\end{remark}

\begin{remark}
The lower mass condition~\eqref{eq:LowerMassCondition} is a standard regularity condition in the analysis of nearest-neighbor methods, see, e.g.,~\cite{Leluc2025,Evans2002,Audibert2007}. Note that we require neither absolute continuity of $\mu$ nor an upper bound on the measure of small balls.

A sufficient condition for~\eqref{eq:LowerMassCondition} with $d=d_\Xi$ is that $\mu$ admits a density $\rho$ with respect to the Lebesgue measure $\mathcal{L}^{d_\Xi}$, $\rho$ is bounded away from zero on $\Xi$, and $\Xi$ satisfies
\begin{equation}\label{eq:GeometricCondition}
\mathcal{L}^{d_\Xi}\big(\mathcal{B}(\xi,r)\cap\Xi\big) \ge \tilde{c}_0 r^{d_\Xi}, \quad \xi\in\Xi,\quad 0<r\le r_0 
\end{equation}
for some $\tilde{c}_0,r_0>0$. In this case,~\eqref{eq:LowerMassCondition} holds with $c_0=\tilde{c}_0\operatorname*{ess\,inf}_\Xi \rho$. The geometric condition~\eqref{eq:GeometricCondition} is satisfied, for instance, by compact convex sets with nonempty interior (see~\cite[Proposition 2.1]{Evans2002}) and closures of bounded Lipschitz domains. 

Examples with $d<d_\Xi$ include uniform distributions on compact smooth submanifolds, like $\Xi=\mathbb{S}^2\subset\R^3$. Conversely, the effective dimension may exceed $d_\Xi$ if the density vanishes too rapidly, e.g., for the $\mathrm{Beta}(2,1)$ distribution on $[0,1]$, for which $d=2$, or if the support lacks geometric regularity, e.g., for the uniform distribution on the unit ball with respect to the quasi-norm $\norm{\cdot}_p$, $0<p<1$, for which $d=1+(d_\Xi-1)/p$.
\end{remark}

The following result establishes measurability and integrability of the random sequence generated by Algorithm~\ref{alg:Algo}. Measurability is stated with respect to the Borel $\sigma$-algebra of $H$. Since $H$ is separable, weak measurability and Borel measurability coincide; see, e.g., \cite[Proposition 1.1.1]{Hytonen2016}. By the Pettis measurability theorem (cf.~\cite[Theorem 1.1.6]{Hytonen2016}), these coincide with strong measurability. For sequences $p_n = p_n(\xi_1, \dots, \xi_{n-1})$, measurability is understood with respect to the history $\mathcal{F}_{n-1}$ and for a random function $f_n(\xi)= f_n(\xi_1, \dots, \xi_{n-1}, \xi)$, joint measurability means measurability with respect to $\mathcal F_{n-1}\otimes\mathcal B(\Xi)$. 

\begin{lemma}\label{lem:WeightsMeasurable}
Let Assumption~\ref{assum:GeometryAndRegularity} hold. Then, for every $n\ge 1$,
\begin{enumerate}
    \item $u_n$ and $h_n$ are $\mathcal{F}_{n-1}$-measurable,
    \item $H_n$ is jointly $\mathcal{F}_{n-1}\otimes\mathcal{B}(\Xi)$-measurable,
    \item $\hat{g}_n$ is $\mathcal{F}_n$-measurable,
    \item it holds $\E{\norm{u_n}_H^2+\norm{h_n}_H^2+\norm{\hat{g}_n}_H^2+\norm{e_n}_H^2}<\infty$.
\end{enumerate}
\end{lemma}
\begin{proof}
We prove our claims by induction. Since $u_1$ is deterministic, $H_1=0$, and $\hat{g}_1=G(u_1,\xi_1)$, the assertion holds for $n=1$. 

Now, let $n\ge2$ and suppose the claims hold for all previous iterations. Since $\pi_\U$ is continuous, the update
\[
u_n = \pi_\U(u_{n-1}-\tau_{n-1}\hat{g}_{n-1})
\]
is $\mathcal{F}_{n-1}$-measurable. Consequently, for $i<n$, the distance functions
\[
d_{i,n}(\xi):=\norm{u_n-u_i}_H^2 + \norm{\xi-\xi_i}_\Xi^2
\]
are jointly $\mathcal{F}_{n-1}\otimes\mathcal{B}(\Xi)$-measurable. By construction~\eqref{eq:DefinitionWeights}, we have
\[
\mathbf{1}_{A_{j,n}^{(n-1)}}(\xi) = \prod_{i<j}\mathbf{1}_{\{d_{j,n}(\xi)\le d_{i,n}(\xi)\}}\prod_{j<i<n}\mathbf{1}_{\{d_{j,n}(\xi)< d_{i,n}(\xi)\}},
\]
which yields the joint measurability of this quantity. Here, $\mathbf{1}_A$ denotes the indicator function of a set $A$, which takes the value one on $A$ and zero elsewhere. By continuity of $G$, the joint measurability of $H_n$ follows from the identity
\[
H_n(\xi)=\sum_{j=1}^{n-1}\mathbf{1}_{A_{j,n}^{(n-1)}}(\xi)G(u_j,\xi_j).
\]
By construction, for each fixed realization of the sample history, $H_n$ is a (strongly) measurable $H$-valued simple function, making it $\mu$-Bochner integrable.
Now, 
\[
h_n=\int_\Xi H_n(\xi)\mu(\D\xi)
\]
is $\mathcal{F}_{n-1}$-measurable. Finally, since $\xi_n$ is $\mathcal{F}_n$-measurable, so are $G(u_n,\xi_n)$, $H_n(\xi_n)$, and
\[
\hat{g}_n = h_n + G(u_n,\xi_n)-H_n(\xi_n),
\]
closing the induction. It remains to prove square integrability. By compactness of $\Xi$ and continuity of $G$, we have
\[
C_G:=\sup_{\xi\in\Xi}\norm{G(u_1,\xi)}_H < \infty.
\]
Setting 
\[
D_n := \max_{1\le i\le n}\norm{u_i-u_1}_H,
\]
the joint Lipschitz continuity of $G$ yields
\[
\sup_{\xi\in\Xi}\norm{G(u_i,\xi)}_H \le C_G+L_G D_n,\quad i\le n.
\]
By construction of $H_n$ and $h_n$, we therefore have
\[
\norm{\hat{g}_n}_H \le 3(C_G+L_G D_n).
\]
Since $\pi_\U(u_1)=u_1$, non-expansiveness of the projection yields
\[
D_{n+1} \le D_n+\tau_n\norm{\hat{g}_n}_H \le (1+3L_G\tau_n)D_n+3C_G\tau_n.
\]
Since $D_1=0$ and the step sizes are deterministic, $D_n$ admits a finite deterministic upper bound for every fixed $n$. The preceding estimates also bound $h_n$, $\hat{g}_n$ and $g(u_n)$, and hence $e_n=\hat{g}_n-g(u_n)$. Consequently, all four quantities are square-integrable.
\end{proof}
The first important property of the CARGO  estimator is its conditional unbiasedness and its conditional variance.

\begin{lemma}\label{lem:UnbiasedError}
Let Assumption~\ref{assum:GeometryAndRegularity} hold. Then, for all $n\in\N$, we have almost surely
\[
\E{e_n\mid \F_{n-1}}=0
\]
and
\[
\E{\norm{e_n}_H^2\mid \F_{n-1}} \le \int_\Xi\norm{G(u_n,\xi)-H_n(\xi)}_H^2\mu(\D\xi).
\]
\end{lemma}
\begin{proof}
By Lemma~\ref{lem:WeightsMeasurable} and independence of $\xi_n$ from $\F_{n-1}$, it holds almost surely
\[
\E{G(u_n,\xi_n)-H_n(\xi_n)\mid\F_{n-1}} = \int_\Xi \big(G(u_n,\xi)-H_n(\xi)\big)\mu(\D\xi),
\]
proving the first part. Using
\[
\E{\norm{Y-\E{Y\mid\F}}_H^2 \mid\F} \le \E{\norm{Y}_H^2\mid\F}
\]
with $Y=G(u_n,\xi_n)-H_n(\xi_n)$ proves the second part. The integral on the right-hand side is finite for all $n$ by the fourth claim in Lemma~\ref{lem:WeightsMeasurable}.
\end{proof}

Next, we establish convergence rates for the approximation error of our nearest-neighbor predictor. The main difficulty is that the event ${\{\NNk{n-1}{n}{\xi}=i\}}$ is generally not independent of $u_i$. Thus, rather than estimating the nearest-neighbor distance directly, we construct a reference index $\kappa_n(\xi)$, which is searched backwards in time.
\begin{lemma}\label{lem:PastOnlyPredictor}
    Under Assumption~\ref{assum:GeometryAndRegularity}, for every $n\ge1$,
    \[
    \E{\norm{e_n}_H^2} \le C_\mathrm{pred}\left(M_n+n^{-2/d}\right),\quad M_n:=\max_{\lceil n/2\rceil\le i\le n} \E{\norm{u_i-u^\ast}_H^2}.
    \]
    The constant $C_\mathrm{pred}$ can be chosen independent of $n$ as
    \[
    C_\mathrm{pred}:=2L_G^2\max\{4,C_\Xi\},\quad C_\Xi:=b_d\left(\frac{6b_d}{c_0}\right)^{2/d}\max\left\{1,\frac{\operatorname{diam}(\Xi)}{r_0}\right\}^2,
    \]
    with $b_d:=1+2/d$ and $c_0,r_0,L_G$ as in Assumption~\ref{assum:GeometryAndRegularity}.
\end{lemma}
\begin{proof}
Set $R_\Xi:=(b_d/c_0)^{1/d}\max\{1,\operatorname{diam}(\Xi)/r_0\}$. By~\eqref{eq:LowerMassCondition}, we have $c_0r_0^d\le1$, i.e., $c_0^{-1/d}\ge r_0$. Together with $b_d>1$, this yields $R_\Xi\ge r_0\max\{1,\operatorname{diam}(\Xi)/r_0\}\ge \operatorname{diam}(\Xi)$. Consequently, for $\xi\in\Xi$ and $0<r\le \operatorname{diam}(\Xi)$,
\begin{equation}
\label{eq:inequality-with-law}
\mu\left\{\zeta\in\Xi\,:\, \norm{\zeta-\xi}_\Xi \le r\right\} \ge c_0\min\{r,r_0\}^d \ge \frac{c_0r^d}{\max\{1,\operatorname{diam}(\Xi)/r_0\}^d} \ge \frac{b_d}{R_\Xi^d}r^d.
\end{equation}
For $n=1$, the variance bound $\E{\norm{e_1}_H^2}\le L_G^2\operatorname{diam}(\Xi)^2\le C_\mathrm{pred}$ proves the claim. For $n\ge2$, set $s_n:=\lceil n/2\rceil$ and $\nu_n:=\lfloor n/2\rfloor$. The samples $\xi_{s_n},\ldots,\xi_{n-1}$ are numbered by ranks $1,\ldots,\nu_n$ from oldest to newest. For each rank, we assign the radii $r_1:=R_\Xi$ and $r_\ell:=R_\Xi(\ell-1)^{-1/d}$, $2\le\ell\le\nu_n$. For each $\xi\in\Xi$, we search our samples backwards and select the first sample whose distance to $\xi$ is at most its assigned radius. Note that, since $r_1\ge\operatorname{diam}(\Xi)$, this procedure always terminates. More precisely, define
\begin{align*}
    \ell_n(\xi) &:= \max\left\{1\le\ell\le\nu_n\,:\, \norm{\xi_{s_n+\ell-1}-\xi}_\Xi \le r_\ell\right\}, \\
    \kappa_n(\xi) &:= s_n+\ell_n(\xi)-1.
\end{align*}
For fixed  $\xi\in\Xi$ and $2\le q\le\nu_n$, let $p_q(\xi):=\mu\left\{\zeta\in\Xi\,:\,\norm{\zeta-\xi}_\Xi\le r_q\right\}$. Since each sample has law $\mu$, $p_q(\xi)$ is the probability that the sample at rank $q$ lies within its assigned search radius. For $r_q<\operatorname{diam}(\Xi)$,~\eqref{eq:inequality-with-law} with $r=r_q=R_\Xi(q-1)^{-1/d}$ gives
\[
p_q(\xi)\ge\frac{b_d}{R_\Xi^d}r_q^d=\frac{b_d}{q-1}.
\]
Using $1-x\le e^{-x}$, we obtain
\[
1-p_q(\xi) \le \exp(-p_q(\xi)) \le \exp\left(-\tfrac{b_d}{q-1}\right),
\]
giving an upper bound to the probability of rejection at rank $q\ge2$. The same bound holds for $r_q\ge\operatorname{diam}(\Xi)$, since then $p_q(\xi)=1$. For fixed $\xi\in\Xi$ and $\ell\in\{1,\ldots,\nu_n\}$, the selected rank is at most $\ell$ precisely when all samples at higher ranks lie outside their assigned radii:
\[
\left\{\ell_n(\xi)\le\ell\right\} = \bigcap_{q=\ell+1}^{\nu_n}\left\{\norm{\xi_{s_n+q-1}-\xi}_\Xi > r_q\right\}.
\]
These events are independent, as they depend on different independent samples. Thus,
\begin{align}
\Pp{\ell_n(\xi)\le\ell} &= \prod_{q=\ell+1}^{\nu_n}\big(1-p_q(\xi)\big) \le \prod_{q=\ell+1}^{\nu_n} \exp\left(-\tfrac{b_d}{q-1}\right)\nonumber \\ 
&= \exp\left(-b_d\sum_{q=\ell}^{\nu_n-1}\frac{1}{q}\right) \le \left(\frac{\ell}{\nu_n}\right)^{b_d}, \label{eq:ProbabilityBound}
\end{align}
where the last inequality follows from
\[
\sum_{q=\ell}^{\nu_n-1}\frac{1}{q}\ge \int_\ell^{\nu_n}\frac{1}{t}\D t = \ln\left(\frac{\nu_n}{\ell}\right).
\]
For $k\in\{1,\ldots,\nu_n\}$, telescoping gives
\[
k^{-2/d}-\nu_n^{-2/d} = \sum_{\ell=k}^{\nu_n-1}\left(\ell^{-2/d}-(\ell+1)^{-2/d}\right) = \sum_{\ell=1}^{\nu_n-1}\left(\ell^{-2/d}-(\ell+1)^{-2/d}\right)\mathbf{1}_{\{k\le\ell\}},
\]
where $\mathbf{1}_{\{k\le\ell\}}$ equals one if $k\le\ell$ and zero otherwise. Choosing $k=\ell_n(\xi)$ and taking expectations gives
\begin{equation}\label{eq:MomentBoundEll}
\E{\ell_n(\xi)^{-2/d}} = \nu_n^{-2/d}+\sum_{\ell=1}^{\nu_n-1}\left(\ell^{-2/d}-(\ell+1)^{-2/d}\right)\Pp{\ell_n(\xi)\le\ell},
\end{equation}
since $\E{\mathbf{1}_{\{\ell_n(\xi)\le\ell\}}}=\Pp{\ell_n(\xi)\le\ell}$. Using
\[
\ell^{-2/d}-(\ell+1)^{-2/d} = \frac{2}{d}\int_\ell^{\ell+1} t^{-1-2/d}\D t\le \frac{2}{d}\ell^{-b_d}
\]
together with~\eqref{eq:ProbabilityBound} and~\eqref{eq:MomentBoundEll} now yields
\begin{align*}
    \E{\ell_n(\xi)^{-2/d}} &\le \nu_n^{-2/d}+\sum_{\ell=1}^{\nu_n-1}\frac{2}{d}\ell^{-b_d}\left(\frac{\ell}{\nu_n}\right)^{b_d} = \nu_n^{-2/d} + \frac{2}{d}\nu_n^{-b_d}(\nu_n-1) \\
    &\le \left(1+\frac{2}{d}\right)\nu_n^{-2/d} = b_d\nu_n^{-2/d}
\end{align*}
For $\ell\ge 2$, we have $\ell-1\ge\ell/2$, which gives
\[
r_\ell^2 = R_\Xi^2(\ell-1)^{-2/d}\le 2^{2/d}R_\Xi^2\ell^{-2/d}.
\]
The same bound holds for $\ell=1$, as $r_1=R_\Xi$. As the selected sample lies within its assigned radius, we have $\norm{\xi_{\kappa_n(\xi)}-\xi}_\Xi^2\le r_{\ell_n(\xi)}^2$. Taking expectations and using ${\nu_n=\lfloor n/2\rfloor\ge n/3}$, we obtain
\[
\E{\norm{\xi_{\kappa_n(\xi)}-\xi}_\Xi^2} \le 2^{2/d} R_\Xi^2\E{\ell_n(\xi)^{-2/d}} \le 2^{2/d}R_\Xi^2 b_d\nu_n^{-2/d}\le \underbrace{6^{2/d}b_d R_\Xi^2}_{= C_\Xi} n^{-2/d}.
\]
For each fixed $\xi$, the event $\{\kappa_n(\xi)=i\}$ depends only on $\xi_i,\ldots,\xi_{n-1}$ and is thus independent of $u_i$. Consequently,
\[
\E{\norm{u_{\kappa_n(\xi)}-u_n}_H^2} \le 2\sum_{i=s_n}^{n-1}\Pp{\kappa_n(\xi)=i}\E{\norm{u_i-u^\ast}_H^2}+2\E{\norm{u_n-u^\ast}_H^2} \le 4M_n.
\]
Using Lemma~\ref{lem:UnbiasedError}, joint Lipschitz continuity and $(a+b)^2\le 2(a^2+b^2)$, $\kappa_n(\xi)$ allows for an estimate for the true nearest-neighbor predictor
\begin{align*}
    \E{\norm{e_n}_H^2} &\le \E{\int_\Xi\norm{G(u_n,\xi)-H_n(\xi)}_H^2\mu(\D\xi)} \\
    &\le 2L_G^2\E{\int_\Xi \min_{1\le i <n}\left(\norm{u_n-u_i}_H^2+\norm{\xi-\xi_i}_\Xi^2\right)\mu(\D\xi)} \\
    &\le 2L_G^2\E{\int_\Xi \left(\norm{u_n-u_{\kappa_n(\xi)}}_H^2+\norm{\xi-\xi_{\kappa_n(\xi)}}_\Xi^2\right)\mu(\D\xi)} \\
    &\le 2L_G^2\left(4M_n+C_\Xi n^{-2/d}\right) \le C_\mathrm{pred}\left(M_n+n^{-2/d}\right).
\end{align*}
\end{proof}

We now combine the preceding results to derive a recursion for the expected squared distance from the minimizer, denoted by
\[
a_n:=\E{\norm{u_n-u^\ast}_H^2}.
\]
\begin{lemma}\label{lem:ErrorRecursion}
    Let Assumption~\ref{assum:GeometryAndRegularity} hold and define $q_\tau := 1-2\lambda\tau+L^2\tau^2$.
    Then, we have
    \begin{equation}\label{eq:MainRecursionAn}
        a_{n+1} \le q_{\tau_n}a_n+C_\mathrm{pred}\tau_n^2\left(M_n+n^{-2/d}\right),
    \end{equation}
    where $C_\mathrm{pred}$ is the constant and $M_n$ is the sequence from Lemma~\ref{lem:PastOnlyPredictor}.
\end{lemma}
\begin{proof}
    First-order optimality conditions of $u^\ast$ yield $u^\ast = \pi_\U\big(u^\ast-\tau g(u^\ast)\big)$ for all $\tau>0$.
    Non-expansiveness of $\pi_\U$ gives
    \[
    \norm{u_{n+1}-u^\ast}_H^2 \le \norm{u_n-u^\ast-\tau_n\big(g(u_n)-g(u^\ast)\big)-\tau_n e_n}_H^2.
    \]
    Taking conditional expectations and using Lemma~\ref{lem:UnbiasedError} to eliminate cross terms, we obtain
    \begin{equation}\label{eq:ConditionalErrorRecursion}
        \begin{split}
        \E{\norm{u_{n+1}-u^\ast}_H^2\mid\mathcal{F}_{n-1}} & \le \norm{u_n-u^\ast\!-\tau_n\big(g(u_n)-g(u^\ast)\big)}_H^2 + \tau_n^2\E{\norm{e_n}_H^2\mid\mathcal{F}_{n-1}} \\
        &\le q_{\tau_n}\norm{u_n-u^\ast}_H^2+\tau_n^2\E{\norm{e_n}_H^2\mid\F_{n-1}}
        \end{split}
    \end{equation}
    almost surely, where the last inequality follows from strong convexity of $j$ and Lipschitz continuity of $g$. Taking expectations and applying Lemma~\ref{lem:PastOnlyPredictor} yields the claim.
\end{proof}
Based on Lemma~\ref{lem:ErrorRecursion}, we establish convergence rates for step sizes of the form
\begin{equation}\label{eq:StepSize}
\tau_n = \frac{\theta}{(n+n_0)^\sigma},\quad \theta>0,\quad n_0\ge0,\quad0\le\sigma\le 1.
\end{equation}
\begin{remark} Different techniques are needed to prove convergence rates for different choices of $\sigma$ and some special cases may arise. Thus, our results are split in separate blocks: Constant step sizes ($\sigma=0$) are considered in Corollary~\ref{cor:ConstantSteps}, harmonic step sizes ($\sigma=1$) in Theorem~\ref{theo:HarmonicSteps}, and $0<\sigma<1$ is analyzed in Theorem~\ref{theo:NonHarmonicSteps}. Nonetheless, the resulting rates are continuous in $\sigma$ and we will see that, assuming all parameters in~\eqref{eq:StepSize} are chosen appropriately, the resulting rate of convergence is given by $n^{-1/d-\sigma/2}$ for $\sigma\in[0,1]$. Formally, the exponent becomes arbitrarily large as $d\searrow0$. For comparison, deterministic (no effective stochastic dimension) gradient descent with a suitable constant step size converges geometrically. Lastly, almost sure strong convergence of the iterates can be guaranteed for $0<\sigma\le1$ with $\sigma+1/d>1/2$, see Theorem~\ref{thm:AlmostSureConv}.
\end{remark}

We first consider the case $\sigma\in(0,1)$.

\begin{theorem}\label{theo:NonHarmonicSteps}
    Under Assumption~\ref{assum:GeometryAndRegularity}, choosing step sizes according to~\eqref{eq:StepSize} with $0<\sigma<1$, we have
    \[
    \left(\E{\norm{u_n-u^\ast}_H^2}\right)^{1/2} = \cOrd{-1/d-\sigma/2}.
    \]
\end{theorem}
\begin{proof}
Set $w_n:=\tau_nn^{-2/d}$. We prove that, for some $K>0$ and all sufficiently large $n$, it holds $a_n\le Kw_n$.

Since $\tau_n\to0$, we have $\tau_n\le\lambda/L^2$ for sufficiently large $n$, and hence $q_{\tau_n}\le 1-\lambda\tau_n$. Now, for every $\lceil n/2\rceil\le i\le n$, we have
\[
\frac{w_i}{w_n}=\left(\frac{n+n_0}{i+n_0}\right)^\sigma\left(\frac{n}{i}\right)^{2/d} \le 2^{\sigma+2/d} =: C_w.
\]
Thus, if there exists $K>0$ (independent of $n$) such that
\[
a_i\le Kw_i,\quad \text{for all $i$ satisfying } \lceil n/2\rceil \le i \le n,
\]
then $M_n\le C_wKw_n$. Furthermore,
\begin{align*}
    \frac{w_{n+1}}{w_n} &= \left(\frac{n+n_0}{n+1+n_0}\right)^\sigma\left(\frac{n}{n+1}\right)^{2/d}\\
    &= \left(1-\frac{1}{n+1+n_0}\right)^\sigma\left(1-\frac{1}{n+1}\right)^{2/d}\\
    &= \left(1-\frac{\sigma}{n}+\cOrd{-2}\right)\left(1-\frac{2}{nd}+\cOrd{-2}\right)\\
    &= 1 - \frac{\sigma+\frac{2}{d}}{n} + \cOrd{-2},
\end{align*}
which means
\[
1-\frac{w_{n+1}}{w_n}=\frac{\sigma+\frac{2}{d}}{n}+\cOrd{-2} = \cOrd{-1} = o\left(\tau_n\right),
\]
since $\sigma<1$. We may therefore choose $N$ sufficiently large such that, for all $n\ge N$,
\[
q_{\tau_n}\le 1-\lambda\tau_n,\quad C_\mathrm{pred}C_w\tau_n\le\frac{\lambda}{4},\quad \frac{w_{n+1}}{w_n}\ge 1-\frac{\lambda}{2}\tau_n.
\]
Having fixed $N$, choose $K$ sufficiently large that
\[
K\ge \max\left\{\frac{4C_\mathrm{pred}}{\lambda}, \max_{N\le j \le 2N}\frac{a_j}{w_j}\right\}.
\]
Thus, it holds
\begin{equation}\label{eq:InductionStart}
a_j\le Kw_j\quad\text{for all }N\le j\le 2N.
\end{equation}
Now, we prove $a_n\le Kw_n$ for all $n\ge 2N$ by induction. Let $n\ge 2N$. By the induction hypothesis and since $\lceil n/2\rceil\ge N$, we have $M_n\le C_wKw_n$. Applying Lemma~\ref{lem:ErrorRecursion} as well as $\tau_n^2n^{-2/d}=\tau_nw_n$, we obtain
\begin{align*}
    a_{n+1} &\le q_{\tau_n}a_n + C_\mathrm{pred}\tau_n^2\left(M_n + n^{-2/d}\right) \\
    &\le (1-\lambda\tau_n)Kw_n + C_\mathrm{pred}C_w\tau_n^2Kw_n + C_\mathrm{pred}\tau_n w_n\\
    &\le Kw_n\left(1-\lambda\tau_n+\frac{\lambda}{4}\tau_n+\frac{\lambda}{4}\tau_n\right) = Kw_n\left(1-\frac{\lambda}{2}\tau_n\right) \le Kw_{n+1},
\end{align*}
closing the induction and proving the claim.
\end{proof}

For harmonic step sizes $\sigma=1$, the rates extend accordingly.
\begin{theorem}\label{theo:HarmonicSteps}
    Let Assumption~\ref{assum:GeometryAndRegularity} hold and let the step sizes be given by~\eqref{eq:StepSize} with $\sigma=1$. Then, if $\lambda\theta\neq 1/2+1/d$, we have
    \[
    \left(\E{\norm{u_n-u^\ast}_H^2}\right)^{1/2}=\cOrd{-\min\{\lambda\theta,1/2+1/d\}}.
    \]
    If $\lambda\theta=1/2+1/d$, the same rate holds with an additional factor $\log(n)^{1/2}$. In particular, choosing $\theta$ large enough that $\lambda\theta > 1/2+1/d$, we have
    \[
    \left(\E{\norm{u_n-u^\ast}_H^2}\right)^{1/2}=\cOrd{-1/2-1/d}.
    \]
\end{theorem}
\begin{proof}
For the chosen step sizes, Lemma~\ref{lem:ErrorRecursion} gives
\begin{equation}\label{eq:MainResultMainEstimate}
    a_{n+1} \le \left( 1-\frac{2\lambda\theta}{n+n_0} + \frac{C_0}{(n+n_0)^2} \right)a_n + \frac{C_1}{(n+n_0)^2}M_n + \frac{C_2}{(n+n_0)^{2+2/d}},
\end{equation}
with some suitable $C_0,C_1,C_2>0$. Given a candidate decay rate $n^{-\beta}$, $\beta>0$, define
\[
b_n:=(n+n_0)^\beta a_n\quad\text{and}\quad B_n:=\max_{1\le j\le n} b_j.
\]
For $\lceil n/2\rceil\le i\le n$, we have
\[
a_i = (i+n_0)^{-\beta}b_i \le 2^\beta(n+n_0)^{-\beta}B_n
\]
and consequently
\begin{equation}\label{eq:MainResultMnEstimateCommon}
M_n\le 2^\beta(n+n_0)^{-\beta}B_n.
\end{equation}
Multiplying~\eqref{eq:MainResultMainEstimate} by $(n+1+n_0)^\beta$ now gives
\begin{align*}
    b_{n+1} &\le \left( 1+\frac{1}{n+n_0} \right)^\beta\left( 1-\frac{2\lambda\theta}{n+n_0}+\frac{C_0}{(n+n_0)^2} \right)b_n \\
    &\qquad+ \frac{C_1(n+1+n_0)^\beta}{(n+n_0)^2}M_n + \frac{C_2(n+1+n_0)^\beta}{(n+n_0)^{2+2/d}}.
\end{align*}
Using
\[
\left( 1+\frac{1}{n+n_0} \right)^\beta = 1+\frac{\beta}{n+n_0}+\cOrd{-2},
\]
the first factor becomes
\[
1-\frac{2\lambda\theta-\beta}{n+n_0}+\cOrd{-2}.
\]
Additionally, by~\eqref{eq:MainResultMnEstimateCommon}, the second term in~\eqref{eq:MainResultMainEstimate} is bounded by
\[
\frac{C}{(n+n_0)^2}B_n.
\]
Lastly, utilizing $b_n\le B_n$, the estimate simplifies to
\begin{equation}\label{eq:MainResultSimplifiedEstimate}
    b_{n+1} \le \left(1-\frac{2\lambda\theta-\beta}{n+n_0}+\frac{C}{(n+n_0)^2}\right)B_n + C(n+n_0)^{\beta-2-2/d}
\end{equation}
for all $n$ sufficiently large. We now choose $\beta$ according to which of the contributing decay rates is slower.
\begin{description}
    \item[Case 1: $2\lambda\theta<1+2/d$.] Choose $\beta=2\lambda\theta$. Then,~\eqref{eq:MainResultSimplifiedEstimate} reads
    \begin{equation}\label{eq:Case1Estimate}
    b_{n+1} \le \left(1+\frac{C}{(n+n_0)^2}\right)B_n + C(n+n_0)^{-1-\varepsilon},
    \end{equation}
    where
    \[
    \varepsilon:= 1+\frac{2}{d}-2\lambda\theta > 0.
    \]
    By definition, $B_{n+1}=\max\{b_{n+1},B_n\}$. Therefore,
    \[
    \left(1+\frac{C}{(n+n_0)^2}\right)B_n+\frac{C}{(n+n_0)^{1+\varepsilon}}\ge B_n
    \]
    together with~\eqref{eq:Case1Estimate} shows
    \begin{equation}\label{eq:Case1EstimateB}
        B_{n+1} \le \left(1+\frac{C}{(n+n_0)^2}\right)B_n + C(n+n_0)^{-1-\varepsilon}.
    \end{equation}
    Iterating~\eqref{eq:Case1EstimateB} yields
    \[
    B_n \le B_N\prod_{k=N}^{n-1}\left(1+\frac{C}{(k+n_0)^2}\right)+C\sum_{j=N}^{n-1}\frac{1}{(j+n_0)^{1+\varepsilon}}\prod_{k=j+1}^{n-1}\left(1+\frac{C}{(k+n_0)^2}\right).
    \]
    Since
    \[
    \sum_{k=N}^\infty\frac{1}{(k+n_0)^2}<\infty,
    \]
    the products are uniformly bounded, as
    \[
    \prod_{k=N}^{n-1}\left(1+\frac{C}{(k+n_0)^2}\right) \le \exp\left(C\sum_{k=N}^\infty\frac{1}{(k+n_0)^2}\right)<\infty.
    \]
    As a consequence, $B_n$ is uniformly bounded. Since 
    \[
    (n+n_0)^{2\lambda\theta}a_n = b_n\le B_n,
    \]
    this directly implies $a_n=\cOrd{-2\lambda\theta}$.
    
    \item[Case 2: $2\lambda\theta=1+2/d$.] Choose $\beta=1+2/d$, which yields
    \[
    B_{n+1}\le \left( 1+\frac{C}{(n+n_0)^2} \right)B_n + \frac{C}{n+n_0}.
    \]
    Following the same steps as in Case 1, we observe that the products remain uniformly bounded, while the summation now grows logarithmically. To be precise, we have
    \[
    B_n\le C+C\sum_{j=N}^{n-1}\frac{1}{j+n_0} = \mathcal{O}(\log n)
    \]
    and thus $a_n=\mathcal{O}\left(n^{-1-2/d}\log n\right)$.
    
    \item[Case 3: $2\lambda\theta>1+2/d$.] Choose $\beta=1+2/d$, which implies $2\lambda\theta-\beta >0$. Therefore, the quadratic term in~\eqref{eq:MainResultSimplifiedEstimate} can be absorbed into the linear term, giving
    \[
    b_{n+1}\le\left(1-\frac{2\lambda\theta-(1+2/d)}{2(n+n_0)}\right)B_n+\frac{C}{n+n_0}.
    \]
    Unlike in Case 1 and Case 2, we do not iterate this inequality and instead construct a uniform upper bound for $B_n$ directly. Choose $N$ sufficiently large and set
    \[
    \overline{B}\ge\max\left\{B_{N},\frac{2C}{2\lambda\theta-(1+2/d)}\right\}.
    \]
    Suppose that $B_n\le\overline{B}$ for some $n\ge N$. Then
    \begin{align*}
        b_{n+1} &\le \left(1-\frac{2\lambda\theta-(1+2/d)}{2(n+n_0)}\right)\overline{B}+\frac{C}{n+n_0}\\
        &= \overline{B}-\frac{1}{n+n_0}\underbrace{\left(\frac{2\lambda\theta-(1+2/d)}{2}\overline{B}-C\right)}_{\ge 0},
    \end{align*}
    which gives $b_{n+1}\le\overline{B}$ and thus
    \[
    B_{n+1}=\max\left\{B_n,b_{n+1}\right\} \le \overline{B}.
    \]
    Starting from $B_{N}\le\overline{B}$, induction therefore gives $B_n\le\overline{B}$ for all $n\ge N$, making $B_n$ uniformly bounded. As a consequence, $a_n = \cOrd{-1-2/d}$.
\end{description}
\end{proof}

For constant step sizes, the convergence rates also extend as expected.
\begin{corollary}\label{cor:ConstantSteps}
    Let Assumption~\ref{assum:GeometryAndRegularity} hold and let $\tau_n=\tau$ with
    \[
    0<\tau < \frac{2\lambda}{L^2+2^{2/d}C_\mathrm{pred}},
    \]
    with $C_\mathrm{pred}$ as in Lemma~\ref{lem:PastOnlyPredictor}. Then
    \[
    \left(\E{\norm{u_n-u^\ast}_H^2}\right)^{1/2} = \cOrd{-1/d}.
    \]
\end{corollary}
\begin{proof}
    We proceed analogously to the proof of Theorem~\ref{theo:NonHarmonicSteps}, now with $w_n:=n^{-2/d}$. By our choice of $\tau$, we have
    \[
    \delta:=q_\tau + 2^{2/d}C_\mathrm{pred}\tau^2 < 1.
    \]
    Assuming that $a_i\le Kw_i$ for all $i\le n$, Lemma~\ref{lem:ErrorRecursion} yields
    \[
    a_{n+1}\le\left(K\delta + C_\mathrm{pred}\tau^2\right)w_n.
    \]
    Since $w_{n+1}/w_n\to 1$, we may choose $K$ and $N$ large enough such that
    \[
    \delta + \frac{C_\mathrm{pred}\tau^2}{K} \le \frac{w_{n+1}}{w_n}\quad\text{for all }n\ge N.
    \]
    Increasing $K$ until $a_i\le Kw_i$ for all $i\le N$, the claim follows by induction.
\end{proof}

\begin{remark}
Convergence rates for objective function values can also be obtained for the case where $\nabla j(u^*) = 0$. By $L$-smoothness of $j$, we have $j(u_n) \leq j(u^*) + \frac{L}{2}\norm{u_n-u^*}_H^2$ so that the expected error can be bounded by
\[
\mathbb{E} [j(u_n)-j(u^*)] \leq \frac{L}{2} \mathbb{E} [\norm{u_n - u^*}_H^2].
\]
For example, Theorem~\ref{theo:HarmonicSteps} under the assumption $\lambda\theta > \frac{1}{2}+\frac{1}{d}$ gives 
\[
\mathbb E[j(u_n)-j(u^*)]
=\mathcal O\!\left(n^{-1-2/d}\right).
\]
\end{remark}

In addition to the convergence rates established above, the decay of approximation error in CARGO  also yields almost sure strong convergence of the iterates in $H$. Moreover, we can slightly relax the classical square-summability requirement on the step sizes. 

\begin{theorem}\label{thm:AlmostSureConv}
    Under Assumption~\ref{assum:GeometryAndRegularity}, let the step sizes be given by~\eqref{eq:StepSize} with $0<\sigma\le 1$ and $\sigma+1/d>1/2$.
    Then
    \[
    \norm{u_n-u^\ast}_H\to0\quad\text{almost surely.}
    \]
\end{theorem}
\begin{proof}
    Since $\tau_n\to0$, we have $q_{\tau_n}\le 1-\lambda\tau_n$ for sufficiently large $n$. Hence, \eqref{eq:ConditionalErrorRecursion} yields
    \[
    \E{\norm{u_{n+1}-u^\ast}_H^2\mid\mathcal{F}_{n-1}} \le (1-\lambda\tau_n)\norm{u_n-u^\ast}_H^2 + \tau_n^2\E{\norm{e_n}_H^2\mid\mathcal{F}_{n-1}}\quad\text{almost surely.}
    \]
    Combining the convergence rates shown in Theorems~\ref{theo:NonHarmonicSteps} and~\ref{theo:HarmonicSteps} with Lemma~\ref{lem:PastOnlyPredictor}, we obtain
    \[
    \tau_n^2\E{\norm{e_n}_H^2} = \mathcal{O}\left(n^{-2\sigma-2/d}+n^{-2}\right).
    \]
    Since $\sigma+1/d > 1/2$, Tonelli's theorem yields
    \[
     \E{\sum_{n=1}^\infty\tau_n^2\E{\norm{e_n}_H^2\mid\mathcal{F}_{n-1}}} = \sum_{n=1}^\infty\tau_n^2\E{\norm{e_n}_H^2} < \infty.
    \]
    Hence, the nonnegative random series inside the expectation is finite almost surely. The almost-supermartingale convergence theorem~\cite[Theorem 1]{Robbins1971} therefore implies that $\norm{u_n-u^\ast}_H^2$ converges almost surely and
    \[
    \sum_{n=1}^\infty \tau_n\norm{u_n-u^\ast}_H^2 < \infty\quad\text{almost surely.}
    \]
    Since $\sum\tau_n=\infty$ we obtain $\liminf_{n\rightarrow \infty} \lVert u_n - u^*\rVert_H =0$ almost surely. Since $\norm{u_n-u^\ast}_H^2$ converges, we obtain convergence to zero on the entire sequence.
\end{proof}

\begin{remark}\label{rem:FamilyAlgorithms}
    The optimal RMSE rate $n^{-1/2-1/d}$ of CARGO  results from the interplay of two mechanisms: nearest-neighbor approximation of stochastic gradients and averaging of conditionally centered residual corrections. These mechanisms suggest a broader class of methods with different allocations of gradient evaluations across optimization updates.

    To illustrate this, suppose that, after $N$ previous evaluations, a batch of $m$ additional evaluations yields a conditionally unbiased gradient estimator with mean-square error of order $m^{-1}N^{-2/d}$. Fix $\vartheta\in[0,1]$ and divide another $N$ evaluations into batches of size $m=N^{1-\vartheta}$, giving $N^\vartheta$ optimization updates. Using step sizes $\tau_k=N^{-\vartheta}$, martingale orthogonality yields 
    \[
    \E{\norm{\sum_{k=1}^{N^\vartheta}\tau_k \bar{e}_k}_H^2} = \mathcal{O}\left(N^\vartheta N^{-2\vartheta}m^{-1}N^{-2/d}\right) = \mathcal{O}\left(N^{-1-2/d}\right).
    \]

    The single-sample endpoint $\vartheta=1$ ($m=1$) has the allocation used by CARGO  with harmonic step sizes. At the opposite endpoint $\vartheta=0$ ($m=N$), each block consists of one constant-step update. Repeating this construction with doubled budget yields geometrically increasing batch sizes. Fixed-step methods with increasing batch sizes are classical, see, for example~\cite[Section 5.2]{Bottou2018} and~\cite{Friedlander2012}, although these works do not exploit the spatial approximation mechanism considered here and therefore do not establish the $n^{-1/2-1/d}$ rate. The analysis of intermediate choices $\vartheta\in(0,1)$ is beyond the scope of this contribution.
\end{remark}

\begin{remark}
    The proofs above assume that the predictor integral $h_n$ in~\eqref{eq:GradientApproximator} is evaluated exactly. In practice, suppose that $h_n$ is replaced by $\tilde{h}_n=h_n+\varepsilon_n$, computed, for example, by using auxiliary randomness independent of the sampling sequence. Enlarge the filtration to include past auxiliary draws and assume $\E{\varepsilon_n\mid\F_{n-1}}=0$ as well as $\E{\norm{\varepsilon_n}_H^2}\le C_\mathrm{int}n^{-2/d}$. The independence argument in Lemma~\ref{lem:PastOnlyPredictor} remains valid under the enlarged filtration. Since the quadrature error is orthogonal to the fresh residual error, we have
    \[
    \E{\norm{e_n+\varepsilon_n}_H^2} = \E{\norm{e_n}_H^2}+\E{\norm{\varepsilon_n}_H^2} \le (C_\mathrm{pred}+C_\mathrm{int})\left(M_n+n^{-2/d}\right).
    \]
    Thus, all rate results extend with $C_\mathrm{pred}$ replaced by $C_\mathrm{pred}+C_\mathrm{int}$.
\end{remark}

\section{Optimality of the convergence rate}
The rate of Theorem~\ref{theo:HarmonicSteps}, in the case of sufficiently large $\theta$, cannot be improved uniformly without imposing additional regularity. This is a direct consequence of $n^{-1/2-1/d}$ being a lower complexity bound for integration of Lipschitz functions, see~\cite{Bakhvalov1959,Novak2016,Dereich2014}.

For $n\in\N$, let $\mathcal{A}_n$ denote the class of all (possibly randomized) algorithms that access $J$ exclusively through at most $n$ evaluations of its stochastic gradient $G$. The evaluation points $(u,\xi)\in\U\times\Xi$ may also be chosen adaptively. For a problem $P$, we denote by $u_P^\ast$ its unique minimizer and by $\hat{u}_n^A(P)$ the output of $A\in\mathcal{A}_n$. We count only evaluations of $G$. Additional sampling from $\mu$, e.g., for integrating the predictor $h_n$, are excluded from the oracle count.
\begin{theorem}[Minimax optimality]\label{theo:OptimalRate}
    For every $d>0$, there exists a class $\mathcal{P}_d$ of problems satisfying Assumption~\ref{assum:GeometryAndRegularity} with exponent $d$ and common constants, as well as constants $0<c_d<C_d$ such that
    \[
    c_d n^{-1/2-1/d}\le\inf_{A\in\mathcal{A}_n}\;\sup_{P\in\mathcal{P}_d} \left(\E{\norm{\hat{u}_n^A(P) - u^\ast_P}_H^2}\right)^{1/2} \le C_d n^{-1/2-1/d}\quad\text{for all }n\in\N.
    \]
    In particular, the upper bound is attained by CARGO  with a suitable choice of step sizes.
\end{theorem}
\begin{proof}
Fix $d_\Xi\in\N$ with $d_\Xi>d$, let $\U=H=\R$, and consider the class $\mathcal{P}_d$ of optimization problems given by
\[
J_f(u,\xi) := \frac{1}{2}\big(u-f(\xi)\big)^2,
\]
where $f=\varphi-\varphi(0)$ and $\varphi$ ranges over the class of $1$-Lipschitz functions on $\R^{d_\Xi}$ considered in~\cite{Dereich2014} for $q=1$. 

Let $\mu$ be the self-similar probability measure as in~\cite[Remark 3]{Dereich2014} obtained by contracting the unit cube towards each of its $m:=2^{d_\Xi}$ vertices, with common contraction factor $a:=m^{-1/d}$ and equal weights $1/m$. By self-similarity and separation of the contracted copies, there exist constants $c_0,c_1,r_0>0$ such that
\[
c_0r^d\le\mu\big(\mathcal{B}(\xi,r)\big)\le c_1r^d,\quad \xi\in\Xi:=\operatorname{supp}(\mu),\quad 0<r\le r_0.
\]
Thus, all problems in $\mathcal{P}_d$ satisfy Assumption~\ref{assum:GeometryAndRegularity} with common constants, in particular $\lambda=L=1$, and have uniformly bounded minimizers
\[
u^\ast_f = \int_\Xi f(\xi)\mu(\D\xi),\quad \norm{u_f^\ast}\le\operatorname{diam}(\Xi).
\]
Since $G_f(u,\xi)=u-f(\xi)$, any algorithm $A\in\mathcal{A}_n$ induces an integration algorithm for $\varphi$ using at most $n+1$ function evaluations and having the same root mean square error (RMSE), by applying $A$ to $f=\varphi-\varphi(0)$ and adding $\varphi(0)$ to its output. Since the contractions satisfy conditions (S1) and (S2) in~\cite{Dereich2014}, the lower bound in~\cite[Proposition 9]{Dereich2014} with $q=1$ and $\beta=d$ yields
\[
\sup_{P_f\in\mathcal{P}_d}\left(\E{\norm{\hat{u}_n^A(P_f)-u_f^\ast}^2}\right)^{1/2} \ge c(n+1)^{-1/2-1/d} \ge c_d n^{-1/2-1/d}
\]
for suitable constants $c,c_d>0$ independent of $A$ and $n$. Taking the infimum over all $A\in\mathcal{A}_n$ establishes the lower bound.

The matching upper bound follows from Lemma~\ref{lem:ErrorRecursion} and Theorem~\ref{theo:HarmonicSteps} with $\sigma=1$ and $\theta>1/2+1/d$, since all regularity constants, the constant $C_\mathrm{pred}$, and the initial errors for a fixed initial iterate are uniformly bounded over $\mathcal{P}_d$.
\end{proof}

\section{Numerical results}
\subsection{Academic example}\label{subsec:AcademicExample}
We first consider a synthetic benchmark to numerically test the predicted rates of convergence depending on the stochastic dimension and choice of step size. To this end, we fix a two-dimensional design space $\U\subset\R^2$ and consider random parameters supported on $[0,1]^{d_\Xi}$. Since, in this example, we will always have $d=d_\Xi$, we denote the stochastic dimension by $d$.

The complete specification of all parameters is given in Appendix~\ref{app:ProblemSetup}. While the specific coefficients are largely arbitrary, the resulting optimization problem has several important structural properties:
\begin{enumerate}
    \item Assumption~\ref{assum:GeometryAndRegularity} is satisfied (with $d=d_\Xi$).
    \item The expected objective is nonseparable and nonquadratic.
    \item The stochastic gradient variance does not vanish at the minimizer.
    \item Quadratic and quartic contributions to the objective depend on the random parameter.
    \item The probability density is nonuniform and asymmetric.
    \item All stochastic coordinates contribute to the objective, while both the expected objective and the variance of each stochastic feature remain independent of $d$.
\end{enumerate}
For each setup, we perform $R=160$ independent realizations with common initial design $u_1=u^\ast+(0.55,-0.45)^\top$ and measure the empirical RMSE
\[
\left(\frac{1}{R}\sum_{r=1}^R\norm{u_n^{(r)}-u^\ast}_2^2\right)^{1/2}.
\]
The integrals of the nearest-neighbor approximations are evaluated either exactly or by high-accuracy numerical quadrature.
\paragraph{Observed convergence rates.}
We investigate the dependence of the observed convergence rate of CARGO  on $d$ and $\sigma$ using the step sizes~\eqref{eq:StepSize}. For $\sigma\in\{0.2,0.4,0.5,0.75\}$, we choose $\theta=\tfrac{0.8}{L}(1+n_0)^\sigma$, giving $\tau_1=0.8/L$, with $n_0=99$ for $\sigma=0.75$ and $n_0=0$ otherwise. For harmonic steps, we set $n_0=\max\{10,\lceil\theta L/0.8\rceil-1\}$. Run lengths and fit intervals are chosen to estimate the asymptotic convergence exponents while reducing the influence of initial transients and finite-sample fluctuations. We use $5000$ iterations, extended for $d=1$ to $10000$ when $\sigma\in\{0.2,0.4\}$ and $20000$ when $\sigma=0.5$. Observed exponents are estimated by least-squares fits. Fit intervals are selected from approximately linear portions of the curves, typically within $1000\le n\le 5000$, while the extended runs are fitted over their second halves.

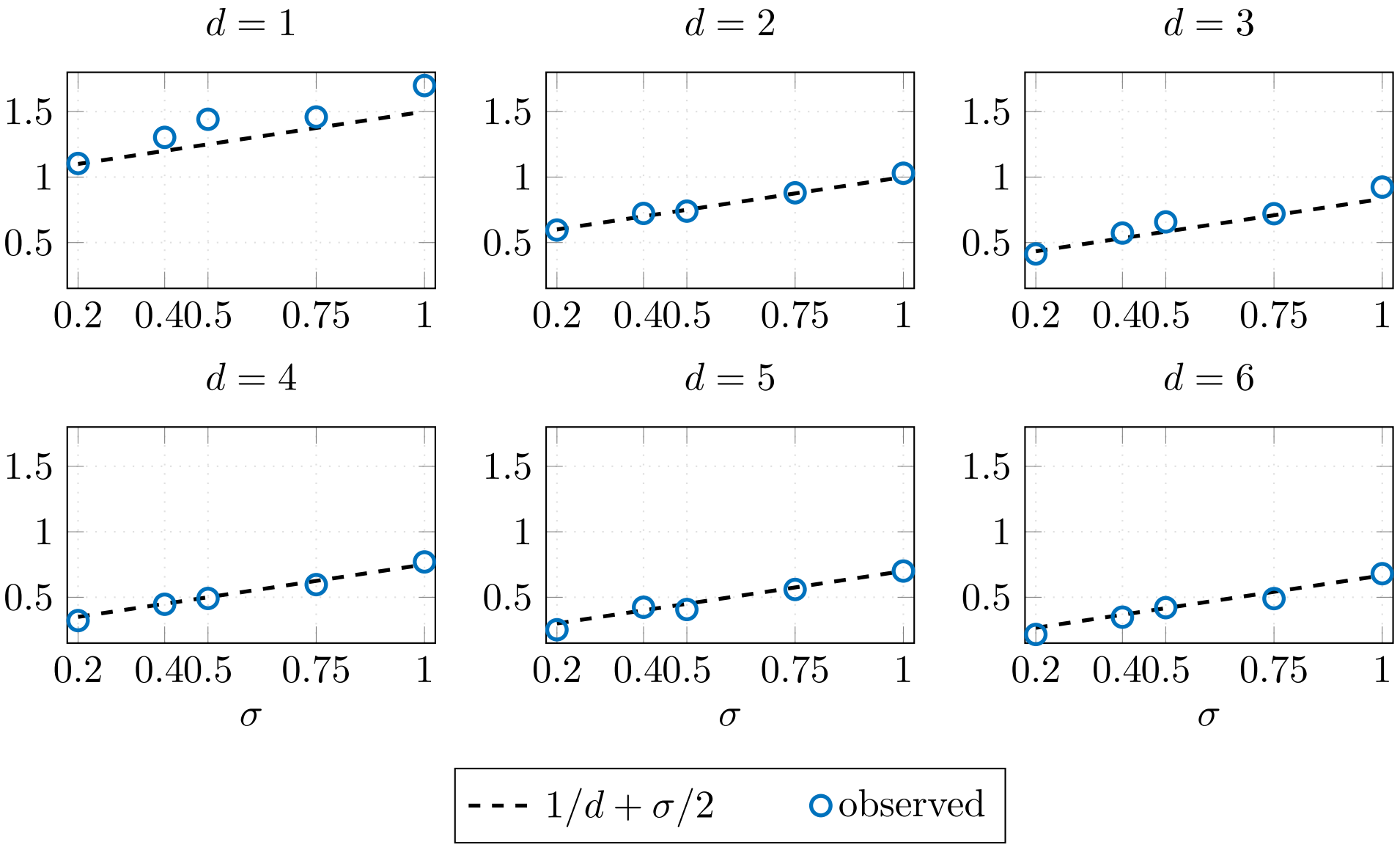
\begin{figure}
    \centering
    \begin{tikzpicture}
\begin{groupplot}[
  group style={
    group size=3 by 2,
    horizontal sep=1cm,
    vertical sep=1.25cm
  },
  width=.375\linewidth,
  height=.27\linewidth,
  xmin=0.175,
  xmax=1.025,
  ymin=0.15,
  ymax=1.80,
  xtick={0.2,0.4,0.5,0.75,1},
  xticklabels={$0.2$,$0.4\;$,$0.5$,$0.75$,$1$},
  grid=major,
  grid style={black!12},
  tick align=inside,
  every axis plot/.append style={line width=1pt}
]

\nextgroupplot[
  title={$d=1$},
  legend to name=tcsgPolynomialSigmaLegend,
  legend columns=2,legend cell align={left},
  legend style={draw=black,fill=white,inner sep=3pt,
  /tikz/every even column/.append style={column sep=8mm}}
]
\addplot[black,dashed,mark=none] coordinates {
  (0.2,1.1) (1,1.5)
};
\addlegendentry{$1/d+\sigma/2$}
\addplot[PlotColor1,only marks,mark=o,mark options={solid,fill=white}, mark size=2.5pt] coordinates {
  (0.2,1.10382) (0.4,1.30318) (0.5,1.44122) (0.75,1.45867) (1,1.69857)
};
\addlegendentry{observed}

\nextgroupplot[title={$d=2$}]
\addplot[black,dashed,mark=none] coordinates {
  (0.2,0.6) (1,1.0)
};
\addplot[PlotColor1,only marks,mark=o,mark options={solid,fill=white}, mark size=2.5pt] coordinates {
  (0.2,0.59559) (0.4,0.72225) (0.5,0.73985) (0.75,0.87982) (1,1.02926)
};

\nextgroupplot[title={$d=3$}]
\addplot[black,dashed,mark=none] coordinates {
  (0.2,0.43333) (1,0.83333)
};
\addplot[PlotColor1,only marks,mark=o,mark options={solid,fill=white}, mark size=2.5pt] coordinates {
  (0.2,0.41297) (0.4,0.57240) (0.5,0.65753) (0.75,0.72007) (1,0.92338)
};

\nextgroupplot[
  title={$d=4$},
  xlabel={$\sigma$}
]
\addplot[black,dashed,mark=none] coordinates {
  (0.2,0.35) (1,0.75)
};
\addplot[PlotColor1,only marks,mark=o,mark options={solid,fill=white}, mark size=2.5pt] coordinates {
  (0.2,0.32195) (0.4,0.44661) (0.5,0.49096) (0.75,0.59658) (1,0.76982)
};

\nextgroupplot[title={$d=5$},xlabel={$\sigma$}]
\addplot[black,dashed,mark=none] coordinates {
  (0.2,0.3) (1,0.7)
};
\addplot[PlotColor1,only marks,mark=o,mark options={solid,fill=white}, mark size=2.5pt] coordinates {
  (0.2,0.25195) (0.4,0.42378) (0.5,0.40646) (0.75,0.55948) (1,0.70010)
};

\nextgroupplot[title={$d=6$},xlabel={$\sigma$}]
\addplot[black,dashed,mark=none] coordinates {
  (0.2,0.26667) (1,0.66667)
};
\addplot[PlotColor1,only marks,mark=o,mark options={solid,fill=white}, mark size=2.5pt] coordinates {
  (0.2,0.21592) (0.4,0.34799) (0.5,0.42064) (0.75,0.48978) (1,0.67997)
};

\end{groupplot}
\path (group c1r2.south west) --
  node[anchor=north,yshift=-10mm]
  {\pgfplotslegendfromname{tcsgPolynomialSigmaLegend}}
  (group c3r2.south east);
\end{tikzpicture}
    \caption{Numerically observed rates and theoretical predictions for different stochastic dimensions $d$ and step size exponents $\sigma$. All results correspond to the benchmark problem discussed in Section~\ref{subsec:AcademicExample}.}
    \label{fig:RatesForSigma}
\end{figure}

With the above parameters and $\lambda\theta=1+1/d$ for harmonic step sizes, Theorems~\ref{theo:NonHarmonicSteps} and~\ref{theo:HarmonicSteps} yield the guaranteed RMSE rate exponent $\beta(d,\sigma) = 1/d+\sigma/2$. A comparison of these predictions with the numerically observed rates of convergence is shown in Figure~\ref{fig:RatesForSigma}.

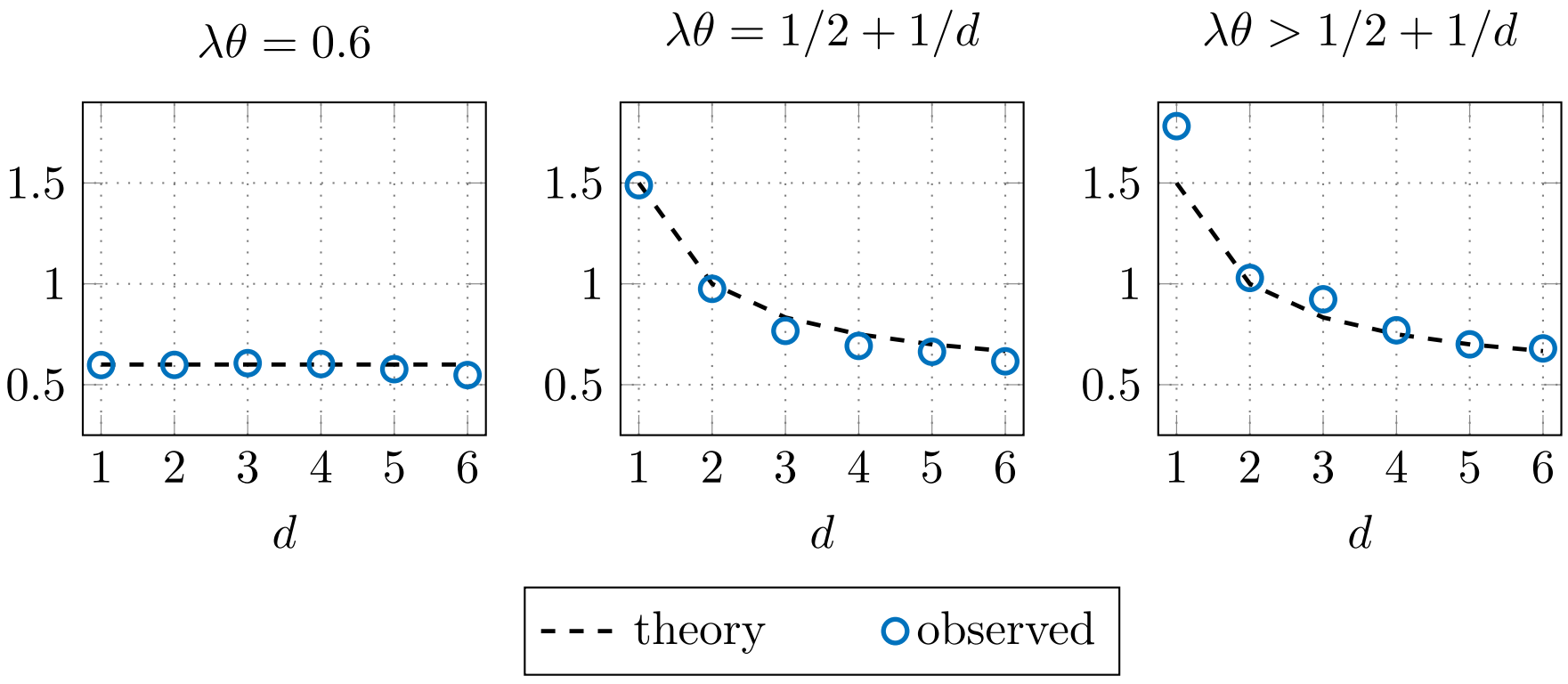
\begin{figure}[h]
    \centering
    \begin{tikzpicture}
\begin{groupplot}[
  group style={group size=3 by 1,horizontal sep=1.0cm},
  width=0.35\linewidth,height=0.31\linewidth,
  xmin=0.75,xmax=6.25,xtick={1,2,3,4,5,6},
  ymin=0.25,ymax=1.9,
  xlabel={$d$},
  grid=major,tick align=inside,clip=true,
  legend columns=2,legend cell align={left},
  legend style={draw=black,fill=white,inner sep=3pt,
  /tikz/every even column/.append style={column sep=8mm}}
]
\nextgroupplot[title={$\lambda\theta=0.6$},
  legend to name=tcsgHarmonicDimensionLegend]
\addplot[black,dashed,line width=0.9pt,mark=none] coordinates {
  (1,0.6) (2,0.6) (3,0.6) (4,0.6) (5,0.6) (6,0.6)
};
\addlegendentry{theory}
\addplot[only marks,color=PlotColor1,mark=o,mark size=2.5pt,
  mark options={solid,fill=white,line width=1.0pt}] coordinates {
  (1,0.597547901033737) (2,0.598234687142194)
  (3,0.606940933743455) (4,0.602419078453538)
  (5,0.577083963319427) (6,0.547826120242496)
};
\addlegendentry{observed}
\nextgroupplot[title={$\lambda\theta=1/2+1/d$}]
\addplot[black,dashed,line width=0.9pt,mark=none,forget plot] coordinates {
  (1,1.5) (2,1) (3,0.833333333333333)
  (4,0.75) (5,0.7) (6,0.666666666666667)
};
\addplot[only marks,color=PlotColor1,mark=o,mark size=2.5pt,
  mark options={solid,fill=white,line width=1.0pt},forget plot] coordinates {
  (1,1.48903464551405) (2,0.975327595422244)
  (3,0.766869410572535) (4,0.692387802930822)
  (5,0.663437497918153) (6,0.616035213693624)
};
\nextgroupplot[title={$\lambda\theta>1/2+1/d$}]
\addplot[black,dashed,line width=0.9pt,mark=none,forget plot] coordinates {
  (1,1.5) (2,1) (3,0.833333333333333)
  (4,0.75) (5,0.7) (6,0.666666666666667)
};
\addplot[only marks,color=PlotColor1,mark=o,mark size=2.5pt,
  mark options={solid,fill=white,line width=1.0pt},forget plot] coordinates {
  (1,1.78181787707245) (2,1.02925900493482)
  (3,0.923377046729431) (4,0.769818551269682)
  (5,0.700103809716587) (6,0.679967235494913)
};
\end{groupplot}
\path (group c1r1.south west) --
  node[anchor=north,yshift=-10mm]
  {\pgfplotslegendfromname{tcsgHarmonicDimensionLegend}}
  (group c3r1.south east);
\end{tikzpicture}
    \caption{Observed rates of CARGO  when applied to the benchmark problem from Section~\ref{subsec:AcademicExample}, using different harmonic step sizes. Results are sorted by the different cases appearing in Theorem~\ref{theo:HarmonicSteps}: $\lambda\theta<1/2+1/d$, $\lambda\theta=1/2+1/d$ and $\lambda\theta>1/2+1/d$. In the second case, the dashed line indicates only the power exponent $1/2+1/d$, not the factor $\sqrt{\log n}$.}
    \label{fig:RatesDifferentTheta}
\end{figure}

Lastly, Theorem~\ref{theo:HarmonicSteps} yields different convergence rates depending on the choice of $\theta$ for harmonic step sizes. To verify this behavior as well, we consider $\lambda\theta\in\left\{0.6,\tfrac{1}{2}+\tfrac{1}{d},1+\tfrac{1}{d}\right\}$, which corresponds to the three different cases in Theorem~\ref{theo:HarmonicSteps}. Numerically observed rates as well as theoretical predictions are shown in Figure~\ref{fig:RatesDifferentTheta}.

\paragraph{Comparison with SG and increasing-batch GD.} While the results presented above support the predicted convergence rates of CARGO, they provide little information about the constants hidden in the estimates. To assess the actual performance of CARGO, we therefore compare it with standard SG as well as the increasing-batch gradient (IB-GD) approach discussed in Remark~\ref{rem:FamilyAlgorithms}. For SG and CARGO, we use identical step sizes with $\sigma=1$ and $\lambda\theta=1+1/d$. IB-GD uses a constant step size of $\tau=2/(\lambda+L)$. The batch size starts at one and doubles every ten updates. For a batch of size $B$, we partition $\Xi$ into $B$ strata of equal $\mu$-probability and draw one independent sample within each stratum. Note that, in contrast to the i.i.d. sampling used by SG and CARGO, this stratified sampling scheme requires explicit knowledge of $\mu$.

Table~\ref{tab:ComparisonSG} reports the empirical RMSE after $5000$ stochastic gradient evaluations for SG and CARGO  as well as $5110$ for IB-GD. At these budgets, CARGO  achieves smaller empirical RMSE values than both comparison methods in every tested dimension. As expected, the improvement over SG is largest for low stochastic dimension and decreases with increasing $d$.

\begin{table}
  \centering
  \begin{tabular*}{.98\linewidth}{@{\extracolsep{\fill}}cccc|cc@{}}
    \toprule
    $d$ & SG & IB-GD & CARGO  & SG/CARGO  & IB-GD/CARGO \\
    \hline
    1 & $4.710\times 10^{-3}$ & $5.024\times 10^{-5}$ & $1.263\times 10^{-5}$ & $372.87$ & $3.98$\\
    2 & $3.957\times 10^{-3}$ & $8.977\times 10^{-4}$ & $3.249\times 10^{-4}$ & $12.18$ & $2.76$ \\
    3 & $3.995\times 10^{-3}$ & $2.365\times 10^{-3}$ & $1.016\times 10^{-3}$ & $3.93$ & $2.33$ \\
    4 & $3.866\times 10^{-3}$ & $3.428\times 10^{-3}$ & $1.838\times 10^{-3}$ & $2.10$ & $1.86$ \\
    5 & $3.976\times 10^{-3}$ & $4.569\times 10^{-3}$ & $2.417\times 10^{-3}$ & $1.65$ & $1.89$ \\
    6 & $3.855\times 10^{-3}$ & $4.816\times 10^{-3}$ & $3.168\times 10^{-3}$ & $1.22$ & $1.52$ \\
    \bottomrule
  \end{tabular*}
    \caption{RMSE of SG, IB-GD and CARGO  for the benchmark problem of Section~\ref{subsec:AcademicExample} after $5000$ iterations of SG and CARGO. IB-GD used $5110$ stochastic gradient evaluations. The last two columns give ratios of the respective errors.}
    \label{tab:ComparisonSG}
\end{table}

\begin{figure}
    \centering
    \begin{tikzpicture}
\begin{axis}[
  width=0.98\linewidth,
  height=0.4\linewidth,
  ymode=log,
  xmin=1,
  xmax=20,
  ymin=1e-5,
  ymax=5e-3,
  xlabel={Stochastic dimension $d$},
  grid=major,
  tick align=inside,
  clip=true,
  legend style = {at={(0.97,0.06)}, anchor=south east}
]

\addplot[
  color=PlotColor1,
  mark=o,mark size=2.5pt,
  mark options={solid,fill=white,line width=1.0pt},
  only marks
] coordinates {
(1,2.02997864642788e-05)
(2,4.054800205491e-05)
(3,0.00022481792827278)
(4,0.000431022161247618)
(5,0.000518612963411726)
(6,0.000611366411607582)
(7,0.000613903977426287)
(8,0.000609302101250872)
(9,0.000608961977325756)
(10,0.000608984714303698)
(11,0.000609006674984632)
(12,0.000609014626397294)
(13,0.00060903466438295)
(14,0.000609034049045043)
(15,0.000609033102216046)
(16,0.000609033120442524)
(17,0.000609033115155341)
(18,0.000609033115322511)
(19,0.000609033113605921)
(20,0.000609033110126708)
};
\addlegendentry{CARGO with $\operatorname{dist}_a$}

\addplot[
  color=PlotColor2,
  mark=square,mark size=2.5pt,
  mark options={solid,fill=white,line width=1.0pt},
  only marks
] coordinates {
(1,0.0012802948107463)
(2,0.00151575926168149)
(3,0.0016086868641068)
(4,0.00174648888525291)
(5,0.00174693277382029)
(6,0.00174816541589747)
(7,0.00174406484607694)
(8,0.0017458315925665)
(9,0.00174583193718273)
(10,0.00174579568072727)
(11,0.00174579229241244)
(12,0.00174579148679144)
(13,0.00174579143295326)
(14,0.00174579174656218)
(15,0.00174579158538361)
(16,0.00174579164403967)
(17,0.00174579190671071)
(18,0.00174579192008161)
(19,0.0017457919201615)
(20,0.00174579191978901)
};
\addlegendentry{SG}

\addplot[
  color=PlotColor3,
  mark=triangle,mark size=2.5pt,
  mark options={solid,fill=white,line width=1.0pt},
  only marks
] coordinates {
(1,2.02997864642788e-05)
(2,6.23819783962263e-05)
(3,0.000157911604565506)
(4,0.000382579681835294)
(5,0.000630656786854879)
(6,0.000501937337643338)
(7,0.000794101404109382)
(8,0.000740977752344983)
(9,0.000975790574508174)
(10,0.000744339501911024)
(11,0.0009707375400584)
(12,0.00118480906968307)
(13,0.00136907901341295)
(14,0.00124766363587509)
(15,0.00139280533548567)
(16,0.00137945446591833)
(17,0.0012329033527102)
(18,0.00157420933682464)
(19,0.00141741958699491)
(20,0.00121183793904539)
};
\addlegendentry{CARGO}

\end{axis}
\end{tikzpicture}
    \caption{Final empirical RMSE for optimal control problem~\eqref{eq:OptContrProblem} after $2000$ iterations for CARGO, SG and CARGO  with adapted nearest-neighbor norm~\eqref{eq:OptControlAdaptedDistance}.}
    \label{fig:OptControl_Results}
\end{figure}
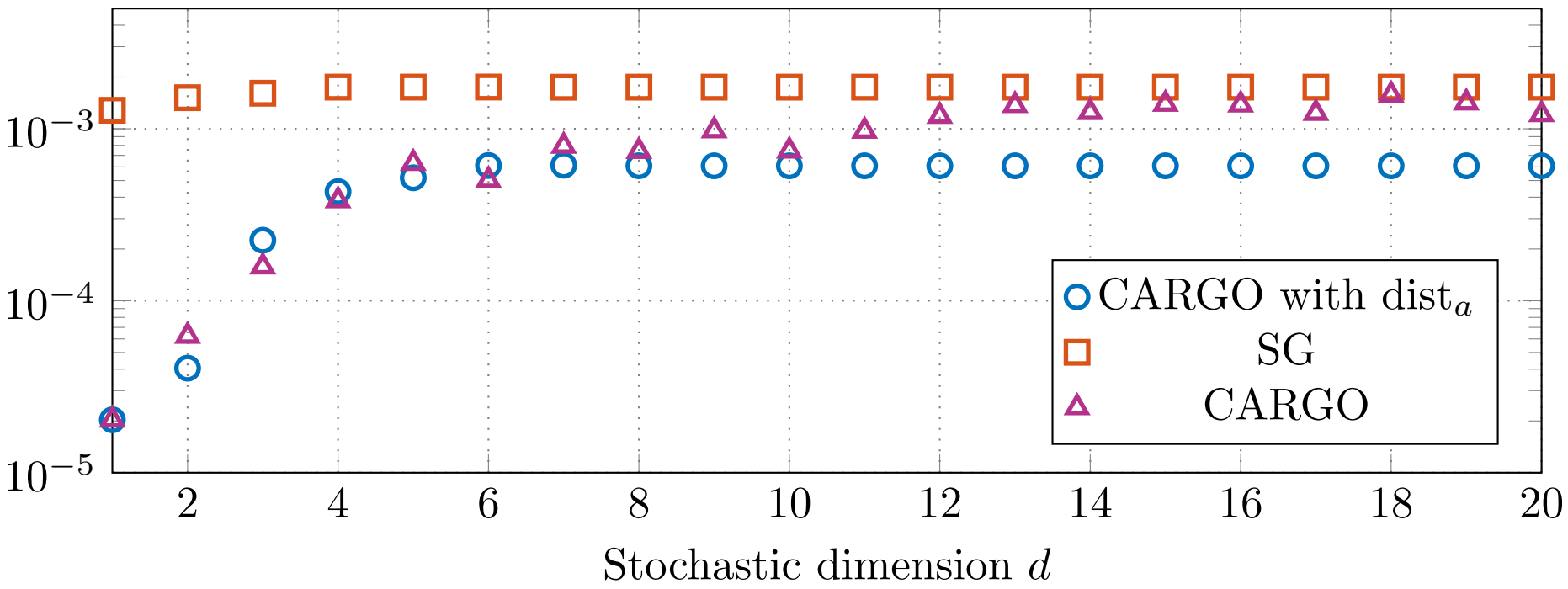

\subsection{An optimal control problem}
To demonstrate an application to optimal control under uncertainty, we choose $D=(0,1)^2$, $\alpha=10^{-4}$ and $\U:=\{u\in L^2(D)\,:\,-1\le u\le 1\text{ a.e.}\}$.  Given a target state $y_d\in L^2(D)$ defined by $y_d(x)=\sin(4\pi x_1)\sin(4\pi x_2)$, we consider the problem
\begin{equation}\label{eq:OptContrProblem}
\begin{aligned}
    \min_{u\in\U}\quad & \frac{\alpha}{2}\norm{u}_{L^2(D)}^2 + \frac{1}{2}\E{\norm{y(u,\xi)-y_d}_{L^2(D)}^2} \\
    \mathrm{s.t.}\quad & -\nabla\cdot\big(a(x,\xi)\nabla y\big)  = u \quad\text{in }D, \quad y=0 \quad \text{on }\partial D.
\end{aligned}
\end{equation}
The diffusion coefficient is represented by a truncated Karhunen--Lo\`{e}ve (KL) expansion
\[
a(x,\xi) = 5 + \sum_{j=0}^{d-1}e^{-\frac{\pi j}{4}}\cos(j\pi x_1)\cos(j\pi x_2)\xi_{j+1},
\]
with all $\xi_j$ being independent and uniformly distributed on $[-\sqrt{3},\sqrt{3}]$. Again, we have $d=d_\Xi$ and therefore refer to the stochastic dimension only by $d$. 

Note that problem~\eqref{eq:OptContrProblem} admits a unique solution $u^\ast\in\U$. Moreover, for each $u\in\U$, the stochastic gradient is given by $G(u,\xi)=\alpha u + p(u,\xi)$ (see, e.g.,~\cite[Section 4]{Geiersbach2020}), with $p(u,\xi)\in H_0^1(D)$ being the solution to the adjoint equation
\begin{equation*}
\begin{aligned}
    -\nabla\cdot\big(a(x,\xi)\nabla p\big)  = y(u,\xi) - y_d \quad  \text{in }D, \quad p = 0 \quad \text{on }\partial D,
\end{aligned}
\end{equation*}
and $y(u,\xi) \in H_0^1(D)$ being the solution to the state equation in \eqref{eq:OptContrProblem}.
Exploiting the specific structure of $G$, when applying CARGO  to problem~\eqref{eq:OptContrProblem}, we will use the deterministic part $\alpha u_n$ directly and only approximate the stochastic part $p(u,\xi)$ by the nearest neighbor model.

\begin{figure}
    \centering
\pgfmathsetlengthmacro{\PDECPanelSep}{0.05\linewidth}
\pgfmathsetlengthmacro{\PDECPanelWidth}
  {(0.97\linewidth - 2*\PDECPanelSep - 3.5em)/3}
\let\PDECPanelHeight\PDECPanelWidth
\pgfmathsetlengthmacro{\PDECBarHeight}{0.5em}
\pgfmathsetlengthmacro{\PDECBarGap}{3.7em}

\begin{tikzpicture}[font=\footnotesize]
\pgfplotsset{
 pdec/field/.style={
   width=\PDECPanelWidth,
   height=\PDECPanelHeight,
   scale only axis,
   xmin=0,xmax=1,ymin=0,ymax=1,enlargelimits=false,
   axis on top,
   axis lines=box,
   tick align=inside,tick pos=left,
   xtick={0,0.5,1},ytick={0,0.5,1},
   xlabel={$x_1$},tick label style={font=\footnotesize},
   title style={font=\footnotesize}},
 pdec/bar/.style={
   width=\PDECPanelWidth,height=\PDECBarHeight,scale only axis,
   ymin=0,ymax=1,enlargelimits=false,
   axis on top,axis lines=box,tick align=inside,tick pos=left,
   ytick=\empty,scaled x ticks=false,
   tick label style={font=\footnotesize},
   xticklabel style={/pgf/number format/fixed},axis line style={thin}}
}

\begin{groupplot}[
 group style={group name=pdec,group size=4 by 1,horizontal sep=\PDECPanelSep},
 pdec/field]
\nextgroupplot[title={$y_d$},ylabel={$x_2$}]
\addplot graphics[xmin=0,xmax=1,ymin=0,ymax=1]
 {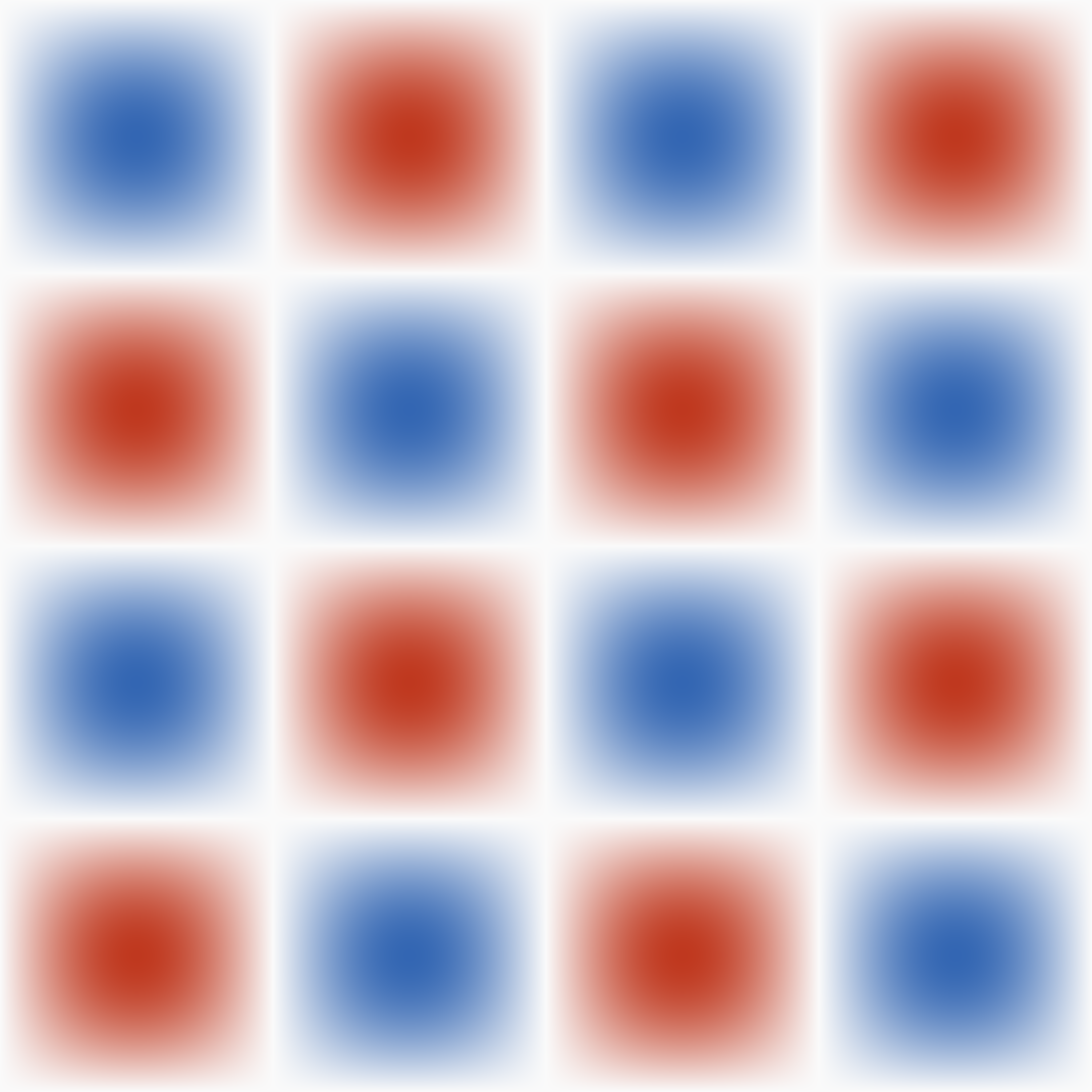};

\nextgroupplot[title={$u^\ast$},yticklabels={}]
\addplot graphics[xmin=0,xmax=1,ymin=0,ymax=1]
 {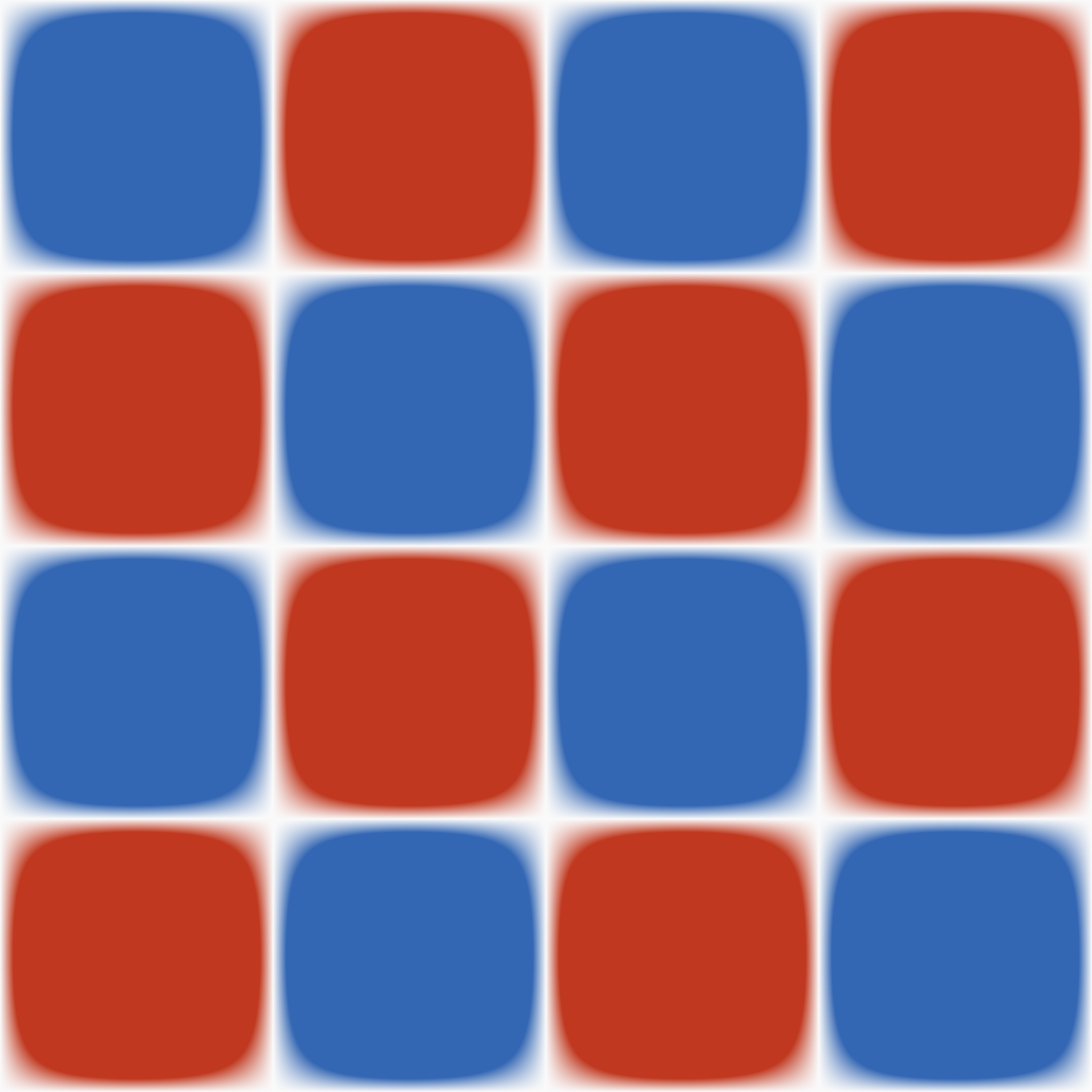};

\nextgroupplot[title={$a(x,\xi^{(42)})$},yticklabels={}]
\addplot graphics[xmin=0,xmax=1,ymin=0,ymax=1]
 {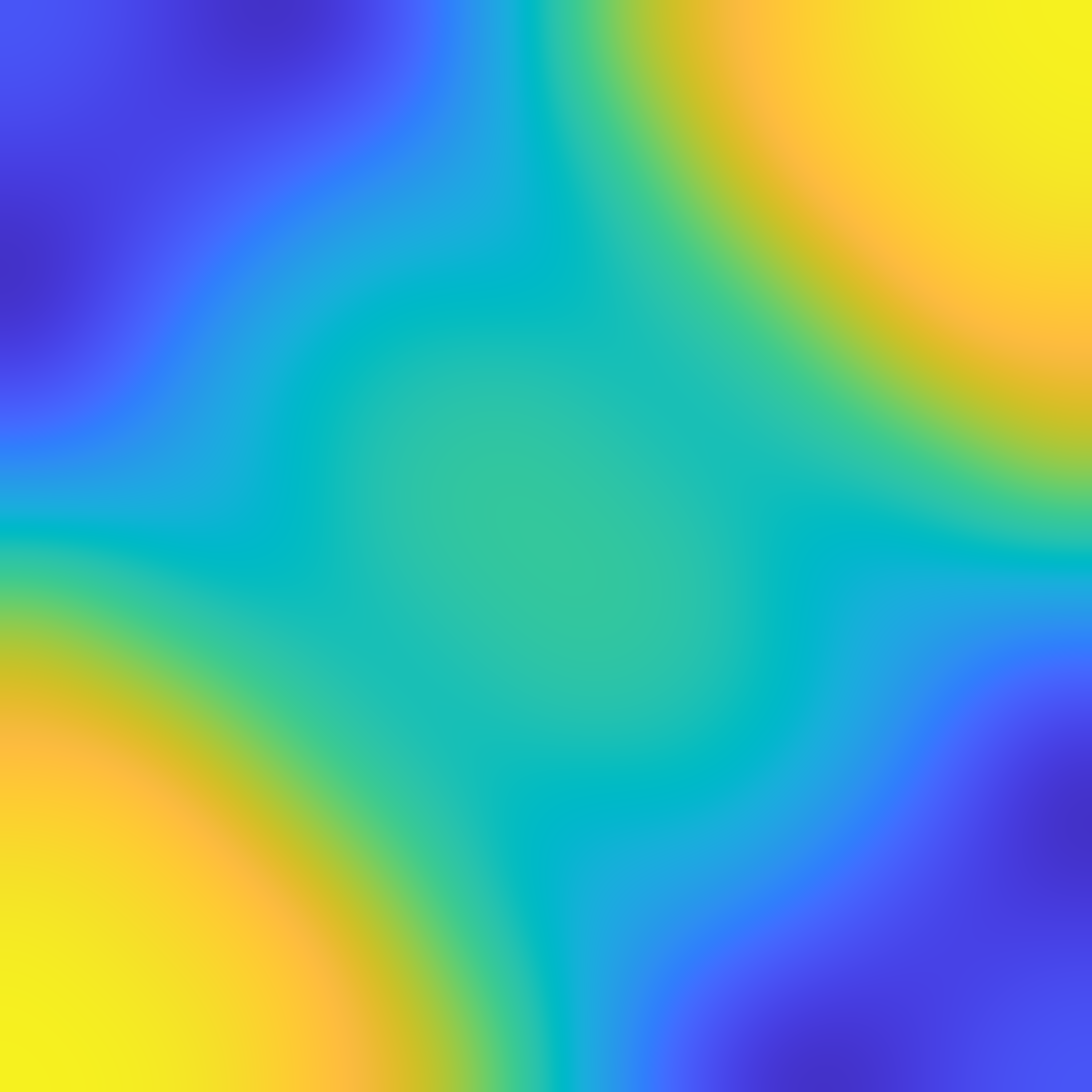};
\end{groupplot}

\begin{axis}[pdec/bar,
 at={(pdec c1r1.south west)},anchor=north west,yshift=-\PDECBarGap,
 xmin=-1,xmax=1,xtick={-1,0,1}]
\addplot graphics[xmin=-1,xmax=1,ymin=0,ymax=1]
 {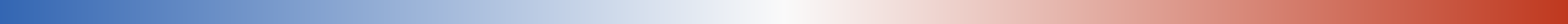};
\end{axis}

\begin{axis}[pdec/bar,
 at={(pdec c2r1.south west)},anchor=north west,yshift=-\PDECBarGap,
 xmin=-1,xmax=1,xtick={-1,0,1}]
\addplot graphics[xmin=-1,xmax=1,ymin=0,ymax=1]
 {Graphics/Control_Colorbar.png};
\end{axis}

\begin{axis}[pdec/bar,
 at={(pdec c3r1.south west)},anchor=north west,yshift=-\PDECBarGap,
 xmin=-1,xmax=1,xtick={-1,1},xticklabels={3.3,4.8}]
\addplot graphics[xmin=-1,xmax=1,ymin=0,ymax=1]
 {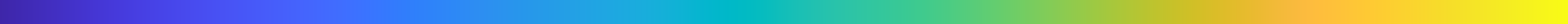};
\end{axis}
\end{tikzpicture}
    \caption{Target $y_d$, optimal control $u^\ast$ and a realization of the diffusion coefficient $a(x,\xi^{(42)})$ of problem~\eqref{eq:OptContrProblem} for $d=20$.}
    \label{fig:OptControlSetup}
\end{figure}

We discretize the state, adjoint and control using continuous piecewise affine finite elements on a triangulated ($60\times60$) grid. The optimal control $u^\ast$ is computed (to high accuracy) in the same discrete control space. Figure~\ref{fig:OptControlSetup} illustrates the target $y_d$, optimal control $u^\ast$ and a realization of the diffusion coefficient $a(\cdot,\xi^{(42)})$ for $d=20$.

For each $d=1,\ldots,20$, we run $10$ realizations of SG and CARGO  with $2000$ iterations each. We choose $u\equiv0$ as initial design and step sizes $\tau_n=20000/(n+20)$ for both algorithms. In addition to the standard nearest-neighbor metric
\[
\operatorname{dist}\big((u,\xi),(v,\zeta)\big)^2 = \norm{u-v}_{L^2(D)}^2 + \norm{\xi-\zeta}_2^2,
\]
there is a more natural candidate on how distances can be weighted in this setting:
\begin{equation}\label{eq:OptControlAdaptedDistance}
\operatorname{dist}_a\big((u,\xi),(v,\zeta)\big)^2 = \norm{u-v}_{L^2(D)}^2 + \norm{a(\cdot,\xi)-a(\cdot,\zeta)}_{L^2(D)}^2.
\end{equation}
Note that, by linear independence of KL modes, both product distances are actually equivalent (in $d=1$, they fully coincide). Thus, both choices yield the same effective stochastic dimension, but practical performance of CARGO  may still change significantly. We run CARGO  with both choices, to compare the difference in performance. In both cases and for all $d=1,\ldots,20$, integration of the nearest-neighbor approximations is carried out using a randomized quasi-Monte Carlo rule with 128 Halton points, which are randomly shifted in each iteration. 

The resulting final empirical RMSE
\[
\left(\frac{1}{10}\sum_{N=1}^{10}\norm{u_{2000}^{(N)}-u^\ast}_{L^2(D)}^2\right)^{1/2}
\]
for each approach is shown in Figure~\ref{fig:OptControl_Results}. Both CARGO  variants achieve a lower empirical RMSE than SG in every tested dimension. While the curve for CARGO  with standard distance metric roughly behaves as expected, i.e., the performance decreases with increasing dimension, curves for SG and CARGO  with $\operatorname{dist}_a$ barely change after $d=6$. The reason lies within the special structure of stochastic terms in this example. The impact of KL modes rapidly declines with increasing order. Using $\norm{\xi-\zeta}_2^2$ as distance measure neglects this structure, weighting all coordinates equally. The adapted metric $\operatorname{dist}_a$ instead exploits this, meaning that increasing the total number of modes barely impacts the quality of the nearest-neighbor approximator.

\subsection{Noninteger effective dimensions}
In all examples considered above, the effective stochastic dimension $d$ and ambient stochastic dimension $d_\Xi$ always coincided and were integers. To verify our results for $d_\Xi\neq d\not\in\N$, we analyze a simple optimization problem on generalized Cantor sets. To be precise, we fix $d_\Xi=1$ and, given $0<a\le 1/2$, construct the sets $C_a\subset[-1,1]$ by repeatedly replacing each interval by its two end intervals of relative length $a$. Thus, the open middle fraction $1-2a$ is removed at every stage. An illustration is given in Figure~\ref{fig:CantorSketch}. At level $k$, we assign uniform probability $2^{-k}$ to each of the $2^k$ subintervals. To normalize the variance, we set
\[
\xi=\sqrt{1-a^2}\sum_{k=0}^{\infty} a^k\varepsilon_k,\quad \Pp{\varepsilon_k=1}=\Pp{\varepsilon_k=-1}=\frac{1}{2},
\]
with independent signs. Its support is given by $\Xi_a=\sqrt{(1+a)/(1-a)}C_a$ and its law $\mu_a$ satisfies $\E{\xi}=0$ and $\operatorname{Var}(\xi)=1$. By construction,~\eqref{eq:LowerMassCondition} is satisfied with the effective dimension
\[
d(a)=\tfrac{\ln 2}{\ln (1/a)},
\]
where $a=1/2$ corresponds to the uniform law on $[-\sqrt{3},\sqrt{3}]$. The objective is chosen as
\begin{equation}\label{eq:ProblemNoninteger}
J(u,\xi)=\tfrac{1}{2}(u-\xi)^2,\quad G(u,\xi)=u-\xi,\quad j(u)=\tfrac{1}{2}(u^2+1).
\end{equation}
Choosing $\U=H=\R$, the unique minimizer is given by $u^\ast=0$.

We pick $a=2^{-1/d}$ for $d\in\{0.4,0.5,0.6,0.7,0.8,0.9,1\}$ and perform $80$ individual runs with $4000$ iterations for both CARGO  as well as SG, starting with initial design $u_1=1$. Step sizes are chosen as $\tau_n=4/(n+4)$. The empirically observed RMSE convergence rates for CARGO  and SG are shown in Figure~\ref{fig:RMSE_Noninteger}. As expected, we see that rates for SG remain close to $1/2$, independent of the effective dimension $d$. Moreover, rates for CARGO  also follow the predictions from Theorem~\ref{theo:HarmonicSteps}, e.g., CARGO  achieves an RMSE decay roughly proportional to $n^{-3}$ for effective dimension $0.4$. Comparisons of the final RMSE of each method, see Table~\ref{tab:Noninteger}, show that the final RMSE of SG is $3$-$6$ orders of magnitude larger than for CARGO .

\begin{figure}
    \centering
    \begin{subfigure}[t]{.48\linewidth}
        \centering
        \providecommand{\CantorSketchWidth}{0.94\linewidth}%
\providecommand{\CantorSketchSep}{9mm}%
\providecommand{\CantorSketchFont}{\normalsize}%
\providecommand{\CantorSketchStroke}{3.2pt}%
\def\CantorSketchA{0.3535}%
\def\CantorSketchLevels{4}%
\pgfmathsetlengthmacro{\CantorBarLength}{\CantorSketchWidth-14mm}%

\newcommand{\DrawCantorInterval}[3]{%
 \begingroup
 \pgfmathtruncatemacro{\ThisLevel}{#1}%
 \pgfmathsetmacro{\ThisLeft}{#2}%
 \pgfmathsetmacro{\ThisRight}{#3}%
 \draw[retained] (\ThisLeft,-\ThisLevel)--(\ThisRight,-\ThisLevel);
 \ifnum\ThisLevel<\CantorSketchLevels\relax
   \pgfmathtruncatemacro{\NextLevel}{\ThisLevel+1}%
   \pgfmathsetmacro{\LeftChildEnd}{\ThisLeft+\CantorSketchA*(\ThisRight-\ThisLeft)}%
   \pgfmathsetmacro{\RightChildStart}{\ThisRight-\CantorSketchA*(\ThisRight-\ThisLeft)}%
   \DrawCantorInterval{\NextLevel}{\ThisLeft}{\LeftChildEnd}%
   \DrawCantorInterval{\NextLevel}{\RightChildStart}{\ThisRight}%
 \fi
 \endgroup%
}%

\begin{tikzpicture}[
 x=\CantorBarLength,y=\CantorSketchSep,font=\CantorSketchFont,
 retained/.style={draw=black,line width=\CantorSketchStroke,line cap=butt},
 dimension/.style={<->,draw=black!60,line width=0.75pt},
 every node/.style={inner sep=1pt}]

\node[above=1.5mm] at (0,0) {$-1$};
\node[above=1.5mm] at (1,0) {$1$};
\DrawCantorInterval{0}{0}{1}
\foreach \k in {0,...,\CantorSketchLevels}{
 \node[anchor=east] at (-0.015,-\k) {$C_a^{(\k)}$};
}

\draw[dimension] (0,-0.55)--(\CantorSketchA,-0.55)
 node[midway,above=1pt] {$a$};
\draw[dimension] (\CantorSketchA,-0.55)--({1-\CantorSketchA},-0.55)
 node[midway,above=1pt] {$1-2a$};
\draw[dimension] ({1-\CantorSketchA},-0.55)--(1,-0.55)
 node[midway,above=1pt] {$a$};
\foreach \x in {0,\CantorSketchA,{1-\CantorSketchA},1}{
 \draw[black!30,densely dotted,line width=0.3pt] (\x,-0.60)--(\x,-0.94);
}

\pgfmathsetlengthmacro{\CantorHalfSide}{0.5*\CantorSketchWidth}%
\coordinate (CantorCenter) at (current bounding box.center);

\pgfresetboundingbox
\path[use as bounding box]
  ([xshift=-\CantorHalfSide,
    yshift=-\CantorHalfSide]CantorCenter)
  rectangle
  ([xshift=\CantorHalfSide,
    yshift=\CantorHalfSide]CantorCenter);
\end{tikzpicture}
        \caption{Construction mechanism for the Cantor sets $C_a$. In this illustration, we chose $a=2^{-3/2}$, resulting in an effective dimension $d=2/3$.}
        \label{fig:CantorSketch}
    \end{subfigure}\hfill%
    \begin{subfigure}[t]{.48\linewidth}
        \centering
        \begin{tikzpicture}
\begin{axis}[
  width=0.98\linewidth,
  height=0.98\linewidth,
  xmin=0.35,
  xmax=1.05,
  ymin=0.3,
  ymax=3.5,
  xlabel={Effective dimension $d$},
  xtick={0.4,0.5,0.6,0.7,0.8,0.9,1},
  ytick={0.5,1,1.5,2,2.5,3},
  grid=major,
  tick align=inside,
  clip=true,
  legend style = {at={(0.97,0.97)}, anchor=north east}
]

\addplot[black,dashed,line width=1.0pt,mark=none,domain=0.4:1, samples=100] {0.5 + 1/x};
\addlegendentry{$1/2+1/d$};

\addplot[only marks,color=PlotColor1,mark=o,mark size=2.5pt,
  mark options={solid,fill=white,line width=1.0pt}] coordinates {
    (0.4,3.13392613671672)
    (0.5,2.62831180166301)
    (0.6,2.20940840402131)
    (0.7,1.92379141316607)
    (0.8,1.74006403115274)
    (0.9,1.65647876409127)
    (1,1.41885627992611)
};
\addlegendentry{CARGO};

\addplot[only marks,color=PlotColor2,mark=square,mark size=2.5pt,
  mark options={solid,fill=white,line width=1.0pt}] coordinates {
    (0.4,0.476897236319494)
    (0.5,0.481419733558398)
    (0.6,0.485857952529106)
    (0.7,0.489963458022271)
    (0.8,0.493556432384055)
    (0.9,0.496518316803862)
    (1,0.498783883058279)
};
\addlegendentry{SG};
    
\end{axis}
\end{tikzpicture}
        \caption{Numerically observed RMSE convergence rates for CARGO  and SG when applied to problem~\eqref{eq:ProblemNoninteger} for different effective dimensions.}
        \label{fig:RMSE_Noninteger}
    \end{subfigure}
    \caption{Construction of $C_a$ and results for~\eqref{eq:ProblemNoninteger}.}
\end{figure}

\begin{table}[]
    \centering
    \begin{tabular*}{.98\linewidth}{@{\extracolsep{\fill}}rrrr@{}}
    \toprule
    $d$ & SG & CARGO  & SG/CARGO  \\
    \midrule
    $0.4$ & $2.31\times10^{-2}$ & $4.10\times10^{-9}$ & $5.62\times10^{6}$ \\
    $0.5$ & $2.32\times10^{-2}$ & $5.69\times10^{-8}$ & $4.07\times10^{5}$ \\
    $0.6$ & $2.32\times10^{-2}$ & $4.76\times10^{-7}$ & $4.88\times10^{4}$ \\
    $0.7$ & $2.32\times10^{-2}$ & $1.78\times10^{-6}$ & $1.30\times10^{4}$ \\
    $0.8$ & $2.32\times10^{-2}$ & $4.94\times10^{-6}$ & $4.70\times10^{3}$ \\
    $0.9$ & $2.32\times10^{-2}$ & $1.14\times10^{-5}$ & $2.04\times10^{3}$ \\
    $1$ & $2.31\times10^{-2}$ & $2.01\times10^{-5}$ & $1.15\times10^{3}$ \\
    \bottomrule
    \end{tabular*}
    \caption{Final RMSE of SG and CARGO  for problem~\eqref{eq:ProblemNoninteger} after $4000$ iterations. The last column also gives the ratio of the respective errors. Both methods use identical step sizes.}
    \label{tab:Noninteger}
\end{table}

\section{Conclusion}
In this contribution, we proposed CARGO, a stochastic gradient method that combines nearest-neighbor sample reuse with a conditionally unbiased residual correction. Under strong convexity, joint Lipschitz continuity and a lower mass condition, suitable harmonic step sizes yield the last-iterate RMSE rate $n^{-1/2-1/d}$, which is minimax-optimal in the gradient-oracle model of Theorem~\ref{theo:OptimalRate}.

The analysis covers the full range of step size exponents $\sigma\in[0,1]$, with corresponding RMSE rates $n^{-\sigma/2-1/d}$ and establishes almost sure strong convergence under mild additional conditions.

Numerical experiments support these predicted dependencies of the RMSE rate on $\sigma$ and $d$. Comparisons with SG and increasing-batch GD illustrate the empirical performance of the method. Moreover, the application to a stochastic PDE-constrained optimal control problem demonstrated the potential of exploiting problem-specific structure through adapted nearest-neighbor metrics. The systematic construction of such metrics remains a topic for future research.

\section*{Statements and declarations}
\paragraph{Funding}
Lukas Pflug and Andrian Uihlein were supported by the Deutsche Forschungsgemeinschaft (DFG, German Research Foundation) under Project ID 416229255, CRC 1411.
\paragraph{Conflict of interest}
The authors have no conflict of interest to disclose.

\paragraph{Data availability}
No external datasets were used in this study. All benchmark problems and methods are specified in the manuscript.

\paragraph{LLM usage}
The authors used large language models (ChatGPT 5.6 and 6.2 Sol) to review and refine mathematical proofs and to construct and implement the synthetic benchmark described in Appendix~\ref{app:ProblemSetup}. The authors take full responsibility for the content of this article.

\bibliography{Literatur}

\appendix
\section{Specification of the academic benchmark}\label{app:ProblemSetup}
For the academic example considered in Section~\ref{subsec:AcademicExample}, we fix $\U=[-1.1,1]\times[-0.9,1.2]$, $\Xi=[0,1]^d$ and $u^\ast=(0.21,-0.17)^\top$. Setting $v:=u-u^\ast$, the stochastic objective is given by
\[
J(u,\xi):=j_0(u)+\tfrac{\alpha}{2}v^\top Sv\phi_1(\xi)+\gamma\left(c_1^\top v\phi_2(\xi)+c_2^\top v\phi_3(\xi)\right)+\tfrac{\eta}{4}(b^\top v)^4\phi_3(\xi),
\]
where 
\[
j_0(u):=\tfrac{1}{2}v^\top Mv+\tfrac{\kappa}{4}\norm{Bv}_4^4.
\]
The scalar coefficients are chosen as $\kappa=0.22$, $\alpha=0.18$, $\gamma=0.28$ and $\eta=0.08$, while matrices and vectors are picked as follows:
\begin{align*}
    M &= Q\begin{pmatrix}0.85 & 0\\0 & 2.9\end{pmatrix}Q^\top, \qquad B=\begin{pmatrix}1&0.62\\-0.38&1.08\end{pmatrix}, \qquad S_0=\begin{pmatrix}0.48&-0.71\\-0.71&-0.31\end{pmatrix},\\ S&=\frac{S_0}{\norm{S_0}_2}, \qquad c_1=\begin{pmatrix}0.7\\-0.4\end{pmatrix},\qquad c_2=\begin{pmatrix}0.25\\0.8\end{pmatrix},\qquad b=\begin{pmatrix}0.8\\-0.6\end{pmatrix},
\end{align*}
with $Q$ denoting the rotation matrix corresponding to an angle of $0.53\,\mathrm{rad}$ and $\norm{\cdot}_2$ denoting the spectral norm for matrices. The probability measure $\mu$ on $\Xi$ is defined through the density
\[
\rho_d(\xi):=1+0.8A_d(\xi_2,\ldots,\xi_d)(2\xi_1-1).
\]
For $d=1$, we set $A_1=1$. For $d\ge2$, $A_d$ is given by
\begin{align*}
    A_d(\xi_2,\ldots,\xi_d):=\tanh\Bigg(&0.31 + \sum_{i=2}^d 0.78^{i-2}p_i(\xi_i) \\
    &+ 0.28\sum_{i=2}^{d-1}0.7^{i-2}\sin\left(\pi\big(\xi_i+\sqrt{2}\xi_{i+1}+(i-1)\omega\big)\right)\Bigg),
\end{align*}
where
\[
p_i(t):=0.72\sin(2\pi i t+\psi_i) + 0.23\cos\big(2\pi(i+\omega)t-0.37\psi_i\big)+0.19(2t-1)^3,
\]
with
\[
\omega:=\tfrac{\sqrt{5}-1}{2},\quad \psi_i:= 2\pi\big((i-1)\omega-\lfloor(i-1)\omega\rfloor\big).
\]
As a consequence, we have $\vert A_d\vert\le 1$ and $0.2\le\rho_d(\xi)\le 1.8$ independently of $d$.

For $\xi$ distributed according to $\rho_d$, the coordinates
\[
z_1:= \xi_1 + 0.8A_d(\xi_2,\ldots,\xi_d)(\xi_1^2-\xi_1),\qquad z_i=\xi_i,\quad i=2,\ldots,d
\]
are jointly uniformly distributed on $[0,1]^d$. The terms $\phi_i$ are then defined as
\begin{align*}
    \phi_1(\xi) &:= \sqrt{\frac{12}{d}}\sum_{i=1}^d\left(z_i-\frac{1}{2}\right), \qquad \phi_2(\xi):= \sqrt{\frac{5}{d}}\sum_{i=1}^d(6z_i^2-6z_i+1), \\
    \phi_3(\xi)&:=\begin{cases}\sqrt{2}\sin(2\pi z_1), & d=1,\\2\sin(2\pi z_1)\cos(2\pi z_2), & d\ge 2.\end{cases}
\end{align*}
By construction, we have $\E{\phi_i(\xi)}=0$ and $\E{\phi_i(\xi)^2}=1$, $i=1,2,3$, independently of $d$. In particular, we have $j=j_0$, with known minimizer $u^\ast$ and strong convexity constant $\lambda=0.85$. For the step sizes, we use the dimension-independent Lipschitz bound
\[
L=2.9+3\kappa\norm{B}_2^4\max_{u\in\U}\norm{u-u^\ast}_2^2 \approx 9.2744.
\]
\end{document}